%% file: main.tex
\documentclass[11pt]{article}
\usepackage{lmodern}
\usepackage[T1]{fontenc}
\usepackage{amsmath,amssymb,amsthm,booktabs,array,tikz}
\usepackage[a4paper,left=25mm,right=25mm,top=22mm,bottom=23mm]{geometry}
\newcommand{\roomfor}[1]{\par\ifdim\dimexpr\pagegoal-\pagetotal\relax<#1\relax\newpage\else\penalty0\fi}
\usepackage{hyperref}
\hypersetup{pdftitle={Planar realizations of degree sequences at the sparse boundary and beyond},
  pdfauthor={Zhe Zhang and Renwen Tian}}
\newtheorem{theorem}{Theorem}[section]
\newtheorem{lemma}[theorem]{Lemma}
\newtheorem{corollary}[theorem]{Corollary}
\newtheorem{proposition}[theorem]{Proposition}
\definecolor{accent}{HTML}{175F73}
\definecolor{warm}{HTML}{AE491E}
\hypersetup{colorlinks=true,linkcolor=accent,citecolor=accent,urlcolor=accent}
\title{Planar realizations of degree sequences\\ at the sparse boundary and beyond}
\author{Zhe Zhang\\[2pt]
  {\small Independent Researcher}\\
  {\small Shanghai, China}\\
  {\small\href{mailto:zz940521@gmail.com}{\nolinkurl{zz940521@gmail.com}}}
  \and
  Renwen Tian\\[2pt]
  {\small School of Mathematical Sciences}\\
  {\small Beijing Normal University, Beijing, China}\\
  {\small\href{mailto:renwen.tian@mail.bnu.edu.cn}{\nolinkurl{renwen.tian@mail.bnu.edu.cn}}}}
\date{}
\makeatletter
\newcommand{\tablecaption}{\def\@captype{table}\caption}
\renewcommand{\maketitle}{%
{\centering
{\Large\bfseries \@title\par}
\medskip{\large\begin{tabular}[t]{c}\@author\end{tabular}\par}
}}
\makeatother
\begin{document}
\maketitle

\begin{abstract}
How many twos must we append to a graphic list to obtain a simple
planar realization? Among graphic lists of length $p\ge4$ with minimum
degree at least three and sum $6p-12$, the largest such minimum is
$\lfloor(p-4)/2\rfloor$, except at $p=7$, where it is two.
The list $((p-1)^3,3^{p-3})$ always attains the maximum. We classify
all maximizers and show that every integer from zero to the maximum
occurs. If a list needs $\delta$ fewer twos than the maximum and
$p>69+12\delta$, at most $5+2\delta$ entries exceed three.
This gives a proof without enumeration for $p\ge70$. The finite check
for smaller orders examines individual lists only through order $41$.

For positive graphic lists of length $n$ with $\ell$ ones we classify
the exceptions at the two even sums just above the bound of Bar-Noy et al.
At $4n-2-2\ell$ the only exception is $(4^5,2)$. At $4n-2\ell$ every
exception has at most seven entries greater than two.
For arbitrary positive lists of sum $S\le4n-2\ell$, deterministic exact
one-pass recognition uses $O(\log n)$ bits in any input order.
When the sum is not supplied separately, this is optimal even for
sorted graphic lists without ones.
\end{abstract}

\section{Introduction}\label{sp:sec:results}
A list is \emph{graphic} if a finite simple graph realizes it and
\emph{potentially planar}, or \emph{planaric}, if a simple planar graph does.
We allow disconnected graphs and
write $x^r$ for $r$ copies of $x$. Erd\H{o}s and Gallai~\cite{sp:eg}
characterized graphic lists by inequalities. Chv\'atal~\cite[Problem~24]{ckk}
and Bondy and Murty~\cite[Appendix~IV, Problem~35]{bm} asked which
graphic lists are planaric. For a graphic list $d$, let $T(d)$ be the
fewest twos we must append to make it planaric. The original vertices
may acquire different neighbours.

A positive graphic list of length $n$ and sum at most $2n-2$ has a forest
realization~\cite{sp:mfcs}. Bar-Noy et al.~\cite{sp:mfcs,bn} proved
that a planar realization exists up to sum $4n-4-2\ell$, where $\ell$ counts the ones.
At the next even sum, Schmeichel and Hakimi~\cite[Theorem~4]{sh} had
already identified the obstruction $(4^5,2)$. Bar-Noy et al.\
asked whether any obstruction at this sum has a leaf, or more than six
vertices and no leaves~\cite[Section~4.4]{sp:mfcs}, \cite[Section~7]{bn}.

\input{example}
\input{wheel}

The multigraphs in Figure~\ref{fig:wheel}(b,c) both have degree list
$(4^5)$ and eight distinct adjacent pairs. A loop raises the subdivision
cost from two to three. Section~\ref{sec:cost} minimizes this cost over
planar multigraphs and extends the calculation to lists with leaves.

\subsection{The two sparse boundaries}\label{sec:boundary-count}
\input{classification}

\subsection{From exceptions to an extremal problem}\label{sec:extremal-question}
On the second boundary, every obstruction except $(4^5)$ can be repaired
by appending just one two (Corollary~\ref{cor:repair}). How many twos
can a list need at larger sums?

Let $h$ be a graphic list of length $p\ge4$ with minimum degree at
least three and sum $6p-12$, the largest allowed by Euler's formula.
By subdivision $(h,2^t)$ is graphic, with $j=t-(p-6)$. Thus for
$p\ge6$ appending $p-6$ twos brings us to the second boundary.

Two exceptions in Theorem~\ref{sp:thm:next} suggest an extremal family.
Joining a triangle to an independent set of size $p-3$ realizes
$g_p=((p-1)^3,3^{p-3})$. At orders six and seven, $g_6$ and $(g_7,2)$
are precisely the obstructions $(5^3,3^3)$ and $(6^3,3^4,2)$.

\input{budget-statement}

The lower bound follows from Bowen's degree-sum inequality for three
vertices~\cite[part~(vi)]{bowen}. Indeed, in a planar realization of
$(g_p,2^t)$ the three designated vertices of degree $p-1$ span at most three edges.
The edges from them to the other vertices form a planar bipartite graph, so
\[
 3(p-3)\le 2(p+t)-4,\qquad
 t\ge\left\lceil\frac{p-5}{2}\right\rceil
   =\left\lfloor\frac{p-4}{2}\right\rfloor .
\]
The cut misses one two at order seven. There, $(g_7,2)$ is still
an obstruction on the second boundary, while $(g_7,2^2)$ lies on
the first. Section~\ref{sec:maximal} settles orders four through seven
and constructs realizations attaining the cut bound for $p\ge8$.
At odd orders from nine on, transferring one unit of degree from
the third large vertex to a three preserves the minimum. The resulting
list $h'_p$ occurs in Proposition~\ref{prop:compact-spectrum} with $k=1$.

For $p\ge8$ a single question gives both the upper bound and the equality cases.
Can we realize $h$ with just $G(p)=B(p)-1$ twos? We pair the missing
incidences of a plane graph on selected vertices. A pair of threes
can supply two units on an edge, and a chain of tetrahedra lets
the same pair absorb arbitrarily many pairs of fives. This is also
the operation that restores deleted pairs in the sparse problem.

If $T(h)\ge B(p)$ then $p\le2T(h)+5$. For $p\ge70$,
Theorem~\ref{thm:stability} with $\delta=0$ therefore leaves at most
five entries outside disjoint pairs of threes. Lemma~\ref{lem:narrow-all}
then rules out every list except those already shown to attain $B(p)$.
More generally, for a deficit $\delta=M(p)-T(h)$, at most $69+12\delta$
entries exceed three, and at most $5+2\delta$ do so if $p>69+12\delta$.
For shorter lists we first apply
the same constructions to entire classes of degree counts.
Section~\ref{sec:finite} verifies the remaining cases. Finally,
Section~\ref{sec:stream} shows how the sparse classification gives
an optimal one-pass recognition algorithm even when graphicality
is unknown.

\clearpage
\section{The minimum number of twos}\label{sec:cost}
\input{threshold}

For $p\ge3$, each loop and each edge missing from a triangulation
uses one unit of the slack in Section~\ref{sec:boundary-count}.
On the upper boundary a six-vertex support must therefore be a
triangulation without loops. A seven-vertex support can afford
one missing edge or one loop. Even at six vertices the edge count
alone does not suffice, as $(5,4^4,3)$ shows
(Appendix~\ref{sp:sec:three}).

\subsection{Growing pairs along an edge}
The following operation explains the role of repeated degrees in
both problems. Taking $i=0$ restores a deleted pair at the sparse
boundary. Taking $g=5$ lets us add any positive even number of fives
for one extra two, as we will need in Section~\ref{sec:cover-edges}.
\input{pair-lemma}

\section{Proof of the two boundary theorems}\label{sec:boundary-proof}
\input{boundary-reduction}
\input{boundary-leaves}

\section{At the triangulation bound}\label{sec:maximal}
Let $h$ have length $p\ge4$, minimum degree at least three and sum
$6p-12$. It is graphic exactly when $\max h\le p-1$. This cap implies
the first two Erd\H{o}s--Gallai inequalities. For $k\ge3$ each tail entry $h_i$ contributes
$h_i+\min\{k,h_i\}\ge6$ after subtracting the total degree sum, giving
$\Delta_k\ge k(k-1)+6(p-k)-(6p-12)=(k-3)(k-4)\ge0$.

\paragraph{Orders four through seven.}
The cap and sum force $g_4$ and $g_5$, realized by the tetrahedron
and the triangular bipyramid. At order six, $h$ lies on the second
boundary. Theorem~\ref{sp:thm:next} leaves just $g_6$ and $(5,4^4,3)$
without a planar realization, since three threes force three fives.
At order seven, $(h,2)$ lies on that boundary and the sole obstruction
of this form is $(g_7,2)$. In each case Theorem~\ref{sp:thm:first}
allows one more two. Subdivision preserves realizability, so these
are precisely the maxima and ties in Theorem~\ref{thm:budget} for $p\le7$.

For the remaining cases take $p\ge8$ and $h$ graphic. By duality, one can complete
$h$ to the degree list of a triangulation by appending a suitable number
of sixes~\cite{eberhard} or equal numbers of fives and
sevens~\cite[Theorems~1.1 and~1.2]{devos}. Each two instead increases
the gap from the triangulation sum by four. The sparse theorem of
Bar-Noy et al.~\cite{bn} gives $T(h)\le p-4$, improved to $p-6$ by
Corollary~\ref{sp:cor:eight}.

\subsection{Three large degrees and the lower bound}\label{sec:spectrum}
\input{spectrum-statement}
\input{spectrum-proof}

Together with Theorem~\ref{thm:budget}, the proposition determines the
whole set of possible minima. For every $p\ge4$ it is
$\{0,1,\ldots,M(p)\}$. The only value beyond the range of the
proposition is $T(g_7)=2$.

\input{nine}
\input{high-vertices}

\section{Realizations below the extremal value}\label{sec:sharp}
\input{narrow}
\input{exact-maximum}
\input{budget-proof}
\input{stability}

\input{exact-finite}

\section{One-pass recognition in the sparse range}\label{sec:stream}
\input{one-pass}

\appendix
\input{boundary-proofs}

\begin{samepage}
\paragraph{Data and acknowledgements.}
Our companion manuscript, \emph{Potentially planar degree sequences:
characterization and complexity}, studies the complexity of testing
$T(h)\le r$ for a given list and budget. The Lean~4
companion~\cite{companion} and the ancillary file \texttt{sparse-lean.zip}
contain the formal proofs and the code to reproduce Section~\ref{sec:finite}.
We thank the members of The Kai Project for helpful discussions.\par
\end{samepage}

\paragraph{Declaration of generative AI use.}
{\raggedright
The authors led the research, developed the mathematical arguments,
and wrote and revised the manuscript. As an additional check on their
proofs, they used OpenAI Codex (GPT~6~Astra) to assist with formalization
in Lean~4 and computational verification in Python. The tool also
assisted with exposition, references, and TikZ figures. The authors
independently verified all proofs, calculations, and references and
take full responsibility for the manuscript and accompanying~code.\par}

\clearpage

\input{references}
\end{document}

%% file: example.tex
Every realization of $(4^5,2)$ is a subdivision of $K_5$. Removing
the degree-two vertex leaves the list $(4,4,4,3,3)$, so the only missing
edge joins its two neighbours. With a second two the adjacencies can change. Take a
wheel with a square rim and draw a two-edge path alongside each of two
opposite rim edges, keeping both edges (Figure~\ref{fig:wheel}(a)).
All five original vertices now have degree four. For $t=2,1,0$ the sums
of $(4^5,2^t)$ are $4n-4$, $4n-2$ and $4n$, respectively, with $n=5+t$.

%% file: wheel.tex
\begin{figure}[htbp]
\centering
\begin{tikzpicture}[x=1cm,y=1cm,line width=.75pt,line join=round,
  core/.style={circle,fill=black,inner sep=1.8pt},
  two/.style={circle,draw=accent,fill=white,line width=.9pt,inner sep=2pt},
  extra/.style={accent,line width=1pt}]
  \foreach \offset/\expanded in {0/1,4.8/0}{
    \begin{scope}[xshift=\offset cm]
      \coordinate (a) at (-1,.48);
      \coordinate (b) at ( 1,.48);
      \coordinate (c) at ( 1,-.48);
      \coordinate (d) at (-1,-.48);
      \coordinate (o) at (0,0);
      \draw (a)--(b)--(c)--(d)--cycle;
      \foreach \v in {a,b,c,d}{\draw (o)--(\v);}
      \draw[extra] (a) .. controls (-.60,1.12) and (.60,1.12) .. (b)
        coordinate[midway] (top);
      \draw[extra] (d) .. controls (-.60,-1.12) and (.60,-1.12) .. (c)
        coordinate[midway] (bottom);
      \foreach \v in {a,b,c,d,o}{\node[core] at (\v) {};}
      \ifnum\expanded=1
        \node[two] at (top) {};
        \node[two] at (bottom) {};
        \node[font=\small] at (0,-1.40) {(a) $(4^5,2^2)$};
      \else
        \node[font=\small] at (0,-1.40) {(b) $M_1$, cost $2$};
      \fi
    \end{scope}
  }
  \draw[->] (1.34,.12)--(3.46,.12) node[midway,above,font=\small]{suppress};
  \draw[<-] (1.34,-.12)--(3.46,-.12) node[midway,below,font=\small]{subdivide};
  \begin{scope}[xshift=8.3cm]
    \coordinate (u) at (-1,.19);
    \coordinate (v) at (1,.19);
    \coordinate (c) at (0,-1);
    \coordinate (d) at (0,-.20);
    \coordinate (a) at (0,.65);
    \draw (u)--(v)--(c)--cycle;
    \foreach \z in {u,v,c}{\draw (d)--(\z);}
    \draw (u)--(a)--(v);
    \draw[extra] (d) .. controls (.23,-.42) and (.23,-.67) .. (c);
    \draw[extra] (a) .. controls (-.52,1.38) and (.52,1.38) .. (a);
    \foreach \z in {u,v,c,d,a}{\node[core] at (\z) {};}
    \node[font=\small] at (0,-1.40) {(c) $M_2$, cost $3$};
  \end{scope}
\end{tikzpicture}
\caption{Suppressing the two vertices marked by open circles in (a) gives the doubled rim
edges in (b). In (c) the extra edge needs one subdivision and the loop
needs two.}
\label{fig:wheel}
\end{figure}
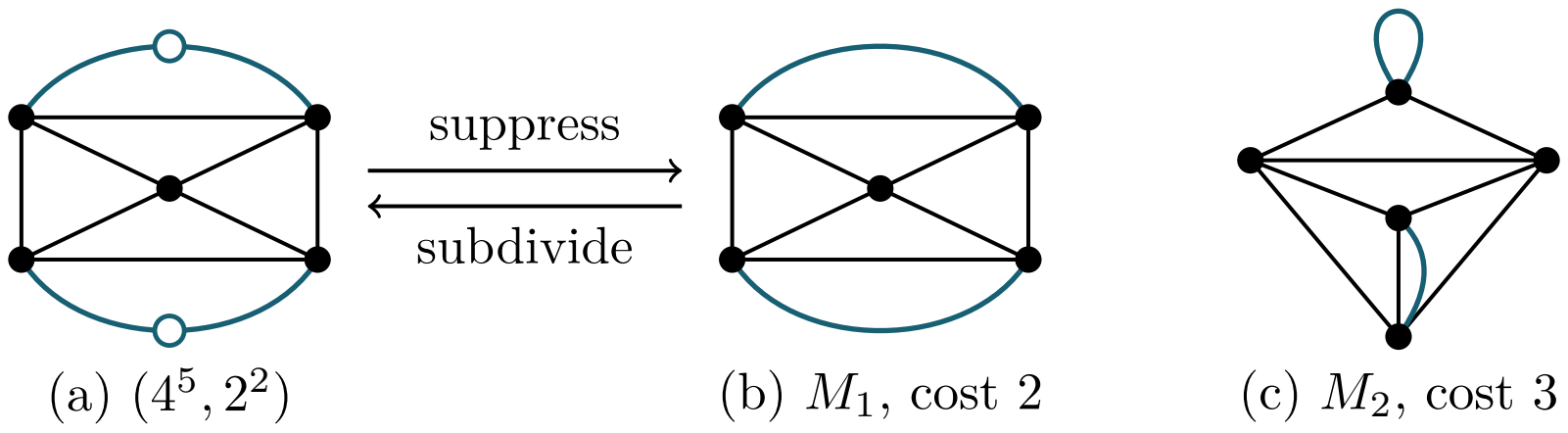

%% file: classification.tex
Zeros correspond to isolated vertices, so we omit them. Let $n$ be the
length of the remaining list, $S$ its sum and $\ell$ the number of ones.
Write
\[
 d=(h_1,\ldots,h_p,2^t,1^\ell),\qquad
 h_1\ge\cdots\ge h_p\ge3,\qquad n=p+t+\ell .
\]
We call the $p$ vertices of degree at least three the \emph{core vertices}.
Their degrees $h_i$ include edges to vertices outside the core.

Mishra et al.~\cite[Theorem~2.11]{mishra} showed that $(4^{n-1},2)$ is
planaric for $n\ge7$. The following extension of the bound of Bar-Noy
et al.~\cite[Theorem~2]{bn} answers both of their questions.

\begin{theorem}\label{sp:thm:first}
A positive graphic list $d$ with $S\le4n-2-2\ell$ is planaric if and only
if $d\ne(4^5,2)$, up to order.
\end{theorem}

For even $S$ put $j=(4n-2\ell-S)/2$. The first and second boundaries
correspond to $j=1$ and $j=0$, respectively. In any realization let $C$ be the core and $\overline{C}$ its complement, and
write $e(X)$ for the number of edges with both ends in $X$. Subtracting the
degree sum on $\overline{C}$ from that on $C$ cancels the edges across the
cut, so
\begin{equation}\label{eq:core-cut}
 e(C)-e(\overline{C})=\tfrac12\bigl(S-2(2t+\ell)\bigr)=2p-j .
\end{equation}
The core spans at least $2p-j$ edges, leaving a slack of $p-6+j$ below
the planar bound $3p-6$ for $p\ge3$. At $j=0$, five core vertices
therefore force $K_5$, and six must span
at least twelve edges. Four or more threes among the six would give
$2e(C)\le4\cdot3+2\cdot5=22$, a contradiction. With exactly three threes,
equality holds throughout $24\le2e(C)\le3\cdot3+3\cdot5$. Each of the
other three vertices is then adjacent to all five of its companions,
forcing a $K_{3,3}$.

\begin{theorem}\label{sp:thm:next}
A positive graphic list $d$ with $S=4n-2\ell$ has no planar realization
exactly in the following cases, up to order.
\begin{enumerate}\setlength{\itemsep}{1pt}
\item $p=5$.
\item $p=6$ and exactly three core vertices have degree three.
\item $p=6$ and $d$ is one of
\[
 (\ell+5,4^4,3,1^\ell),\qquad
 (\ell+6,4^5,2,1^\ell),\qquad (5^5,3,2^2).
\]
\item $p=7$ and $d$ is one of
\[
 (\ell+6,5^2,3^4,1^\ell),\qquad (4^7),\qquad (6^3,3^4,2).
\]
\end{enumerate}
\end{theorem}

Cases~1 and~2 also follow from Schmeichel and Hakimi's necessary
conditions~\cite[Theorems~5(b) and~6]{sh}, with $k=3$ in the latter.
Case~1 includes both families in~\cite[Lemmas~24 and~25]{bn}.
Schmeichel and Hakimi~\cite[Theorem~3]{sh} also list $(5,4^4,3)$,
and $(4^7)$ occurs in Owens's classification of regular lists~\cite{owens}.
For $t\ge3$, cases~1 and~2 exhaust the obstructions. The graphic list
$(5^5,3,2^2)$ shows this is sharp.

\begin{samepage}
\begin{corollary}\label{sp:cor:eight}
At $S=4n-2\ell$ every positive graphic list with $p\ge8$ is planaric.
For every $\ell\ge0$ there is an exception with $p=7$.
\end{corollary}
\begin{proof}
To realize $(\ell+6,5^2,3^4,1^\ell)$ as a simple graph, add a vertex
adjacent to all six vertices of $K_{2,4}$ and attach $\ell$ leaves to it.
Theorem~\ref{sp:thm:next} rules out a planar realization.
\end{proof}
\end{samepage}

Both classifications appeared in our combined preprint~\cite[Section~3]{combined}.
Here Section~\ref{sec:boundary-proof} gives a common reduction for leaves
and cubic vertices. Appendix~\ref{sp:app:proofs} treats both leaf-free cases together.

%% file: budget-statement.tex
For $p\ge4$ let $M(p)$ be the maximum of $T(h)$ over graphic lists
of length $p$, minimum degree at least three and sum $6p-12$.
Write $B(p)=\lfloor(p-4)/2\rfloor$. For $p\ge8$ the construction
in~\cite[Proposition~3.5 and Appendix~A.3]{combined} and
Corollary~\ref{sp:cor:eight} gave $B(p)\le M(p)\le p-6$.
Section~5 of~\cite{combined} asked whether $M(p)=p/2+o(p)$.
We determine $M(p)$ at every order and classify all maximizers.
For odd $p\ge9$ put
$h'_p=((p-1)^2,p-2,4,3^{p-4})$.

\begin{theorem}\label{thm:budget}
For every $p\ge4$,
\[
 M(p)=T(g_p)=B(p)+\mathbf1_{p=7}.
\]
Up to permutation, the only other maximizers are
$h'_p$ for odd $p\ge9$, $(5,4^4,3)$ at order six and
$(6^5,3^4)$ at order nine.
\end{theorem}

%% file: threshold.tex
\begin{corollary}\label{cor:repair}
Every nonplanaric graphic list at $S=4n-2\ell$ becomes planaric
on appending one two, except $(4^5)$, which needs two.
\end{corollary}
\begin{proof}
Appending a two raises $j$ from zero to one. The longer list is graphic
by subdivision, so Theorem~\ref{sp:thm:first} gives a planar realization
unless the new list is $(4^5,2)$. In this case we started from $(4^5)$,
and Figure~\ref{fig:wheel}(a) shows that one more two suffices.
\end{proof}

A planar realization of the longer list may require changing the adjacencies
among the original vertices, as in the wheel. Once we have such a realization,
further twos can be inserted along any edge.

For $p\ge1$ put $H=\sum_i h_i$. If $H+\ell$ is even, let $T(h,\ell)$
be the least $t$ such that $(h,2^t,1^\ell)$ is planaric. When $H$ is even
we abbreviate $T(h,0)$ to $T(h)$ even if $h$ itself is not graphic.
For a graphic list
$d=(h,2^t,1^\ell)$, the number of \emph{additional} twos is
$T(d)=\max\{0,T(h,\ell)-t\}$. When $p=0$ every graphic list is planaric, since all
components are paths or cycles.

\subsection{The cost of a planar multigraph}
In a planar realization, discard components consisting entirely of twos
and replace each maximal chain through twos by a single edge, allowing the
two ends to coincide. This preserves degrees at the ends but may create
parallel edges and loops. Of $k$ parallel nonloop edges, $k-1$ need a
subdivision each. A loop costs two subdivisions, since one would leave parallel edges.

If $\ell>H$, attach $h_i$ leaves to vertex $i$ and pair the remaining
leaves. This gives $T(h,\ell)=0$. Now suppose $\ell\le H$. When each
leaf has a core neighbour, the number of edges left on the core is
\[
 e=(H-\ell)/2.
\]
Let $M$ range over planar multigraphs on the $p$ core vertices having
$e$ edges and $\deg_M(i)\le h_i$. Write $s(M)$ for the number of distinct adjacent pairs of
different vertices and $\lambda(M)$ for the number of loops, with
multiplicity. A loop contributes two to the degree.

\begin{lemma}\label{lem:compact-support}
For $p\ge1$, $\ell\le H$ and $H+\ell$ even,
\[
 T(h,\ell)=e-\max_M\bigl(s(M)-\lambda(M)\bigr).
\]
In particular $(h,2^t,1^\ell)$ is planaric if and only if $t\ge T(h,\ell)$.
\end{lemma}
\begin{proof}
To construct a candidate $M$, choose integers $0\le r_i\le h_i$ summing
to $2e$, pair the vertices with odd $r_i$ by disjoint edges and fill the
remaining even degrees with loops. Given any candidate, attach $h_i-\deg_M(i)$ leaves to
vertex $i$, and subdivide all but one edge in each nonloop parallel class once
and each loop twice. The number of twos in the resulting simple planar graph is
\[
 \underbrace{e-\lambda(M)-s(M)}_{\text{extra nonloop copies}}
 +\underbrace{2\lambda(M)}_{\text{loops}}
 =e-\bigl(s(M)-\lambda(M)\bigr).
\]

Conversely, discard components consisting entirely of twos and
suppress the remaining twos in a simple planar realization.
At most $\ell$ of the $H$ incidences at the core now lead to leaves,
so at least $e$ edges have both ends in the core. Any $e$ of them
give a candidate $M$. Within this selection each loop used at least
two twos and each nonloop parallel class of size $k$ used at least
$k-1$. The corresponding chains have disjoint interiors, so the
cost of $M$ is at most $t$.
\end{proof}

\subsection{The cost at the two boundaries}\label{sec:outline}
Since $S=H+2t+\ell$ and $n=p+t+\ell$, we have
$H-\ell=4p+2t-2j$. For $p\ge1$ and $j\in\{0,1\}$ this ensures
$\ell\le H$. Substituting $e-t=2p-j$ in Lemma~\ref{lem:compact-support} gives
\begin{equation}\label{eq:compact-support}
 d\text{ is planaric}\quad\Longleftrightarrow\quad
 \max_M\bigl(s(M)-\lambda(M)\bigr)\ge 2p-j .
\end{equation}
In~\eqref{eq:core-cut}, $2p-j$ is a lower bound on the number of core edges.
Here the same bound applies to distinct adjacencies after deducting one
for each loop. For $(4^5,2^2)$ the calculation also applies at $j=2$,
giving a target of eight. In Figure~\ref{fig:wheel} the wheel $M_1$
attains eight, whereas $M_2$ reaches only seven.

%% file: pair-lemma.tex
\begin{lemma}\label{sp:lem:pair}
From a planar realization of $(h,2^s)$ with $s\ge2$, one can realize
$(h,g,g,5^{2i},2^{s+g-4})$ for all $g\ge3$ and $i\ge0$.
\end{lemma}
\begin{proof}
First make an adjacent cubic pair at the expense of one two.
If a two has nonadjacent neighbours, suppress it. At another two
subdivide one incident edge and draw a two-edge path beside the
edge joining the old and new twos. Its ends are now cubic.
Otherwise, delete a two with neighbours $u,v$, glue a tetrahedron
along $uv$ and erase $uv$ (Figure~\ref{sp:fig:pair-repair}).
Again the two new vertices are adjacent and cubic.

Now glue a tetrahedron along the edge of the cubic pair, keeping
the edge. Its endpoints become fives, and the opposite edge gives
a fresh adjacent cubic pair. After $i$ repetitions, $g-3$ two-edge
paths beside the last edge raise its endpoints to $g$. The number
of twos is $s-1+(g-3)$.
\end{proof}

\input{pair-insertion}

\subsection{Pairing incidences on a support}
A vertex's \emph{residual degree} is its prescribed degree minus its
present degree. In both boundary problems we will fill residual
degrees using extra copies of edges of a fixed plane graph. At the
triangulation sum we will also need a bound on how many distinct
edges receive copies.

\roomfor{12\baselineskip}
\begin{lemma}\label{sp:lem:multipartite}
Suppose the vertices of a complete multipartite graph have nonnegative
residual degrees of total $2s$. Then $s$ extra copies of its edges fill all
residual degrees if and only if the residual degrees in each part sum to at
most $s$.
If there are $k$ parts, at most $k$ distinct pairs of parts are
needed.
\end{lemma}
\begin{proof}
Each copy joins two different parts, proving necessity. For $s>0$,
arrange the $2s$ residual incidences around a circle in consecutive
blocks by part. Opposite positions belong to different blocks and
give the required copies. During a half-turn the unordered pair of
parts changes only at the images of the $k$ block boundaries.
For $s=0$ no copies are needed.
\end{proof}

%% file: pair-insertion.tex
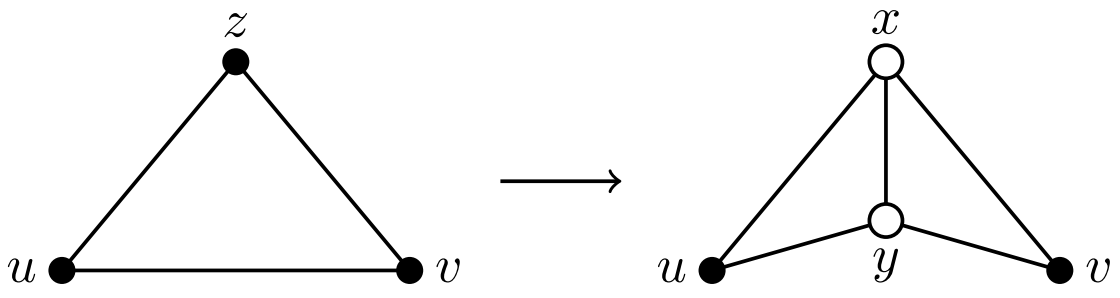
\begin{figure}[htbp]
\centering
\begin{tikzpicture}[x=1cm,y=1cm,line width=.7pt,
  old/.style={circle,fill,inner sep=1.8pt},
  added/.style={circle,draw,fill=white,inner sep=2.2pt},
  every label/.style={font=\small,inner sep=1.5pt}]
  \begin{scope}
    \coordinate (u) at (-1.15,-.59);
    \coordinate (v) at (1.15,-.59);
    \coordinate (z) at (0,.79);
    \draw (u)--(v)--(z)--cycle;
    \node[old,label=left:$u$] at (u) {};
    \node[old,label=right:$v$] at (v) {};
    \node[old,label=above:$z$] at (z) {};
  \end{scope}
  \draw[->] (1.75,0)--(2.55,0);
  \begin{scope}[xshift=4.3cm]
    \coordinate (u) at (-1.15,-.59);
    \coordinate (v) at (1.15,-.59);
    \coordinate (x) at (0,.79);
    \coordinate (y) at (0,-.26);
    \draw (u)--(x)--(v)--(y)--cycle (x)--(y);
    \node[old,label=left:$u$] at (u) {};
    \node[old,label=right:$v$] at (v) {};
    \node[added,label=above:$x$] at (x) {};
    \node[added,label=below:$y$] at (y) {};
  \end{scope}
\end{tikzpicture}
\caption{The adjacent-neighbour case of Lemma~\ref{sp:lem:pair}. Deleting
$z$ and replacing $uv$ by the five edges of $K_4-uv$ gives $x$ and $y$ degree
three and preserves the degrees of $u$ and $v$. Only the affected edges are shown.}
\label{sp:fig:pair-repair}
\end{figure}

%% file: boundary-reduction.tex
A leaf and a cubic vertex admit the same reduction. Removing a
vertex of degree one or three and lowering another entry by one
preserves $j$, provided the lowered entry remains at least two. The two
inverse operations both require a single new neighbour at the
lowered vertex. A leaf can be attached there directly. For a three
we also use an edge of the drawing.

\begin{lemma}\label{sp:lem:insert}
In a simple plane graph with $n$ vertices, $m$ edges and minimum degree
at least two, we can add a three and raise one prescribed degree by one,
leaving all others fixed. If $m<3n-6$, we can instead add a four with
all old degrees fixed.
\end{lemma}
\begin{proof}
For the first move take an edge $wu$ at the prescribed vertex $w$, subdivide
the next edge at $u$ and join its new vertex to $w$ through the intervening
sector. For the second move take two disjoint edges on one face, join their
four ends to a new vertex in that face and erase both edges. This preserves
every old degree and gives the new vertex degree four. To find the two edges,
first consider a disconnected realization. Edges in different components can be placed on the outer face. In a
connected realization Euler gives a nontriangular face, since $m<3n-6$. Its
boundary walk has three distinct vertices in every consecutive triple (minimum
degree two). If every consecutive quadruple repeats a vertex, the walk is
periodic of period three and uses a directed edge twice unless it is a
triangle. Hence the required pair exists.
\end{proof}

\subsection{Reduction to the leaf-free case}\label{sec:leaf-free}
For a leaf-free graphic list the two results needed from the appendix
are as follows. With at most seven core vertices the exceptions are
precisely those in Theorems~\ref{sp:thm:first} and~\ref{sp:thm:next}
with $\ell=0$ (Proposition~\ref{sp:prop:small}). With eight or more,
both boundaries admit planar realizations
(Proposition~\ref{sp:prop:large}).

The key constraint when passing to a shorter list is graphicality.
Index the entries so that $d_1\ge\cdots\ge d_n$
and let $\Delta_k$ be the right side minus the left side of the $k$th
Erd\H{o}s--Gallai inequality~\cite{sp:eg}. For $k\ge3$, each nonleaf
contributes at least four to $d_i+\min\{k,d_i\}$, and each core vertex
contributes at least six. The tail contains at most $\ell$ leaves and at least
$\max\{p-k,0\}$ core vertices. Thus
\begin{equation}\label{eq:eg-margin}
\begin{aligned}
 \Delta_k
 &= k(k-1)+\sum_{i>k}(d_i+\min\{k,d_i\})-S\\
 &\ge k(k-5)+2j+2\max\{p-k,0\}\\
 &\ge (k-3)(k-4)+2(p+j-6).
\end{aligned}
\end{equation}
For $p+j\ge6$ only the first two inequalities remain. Without leaves
the first implies the second, so the degree cap alone suffices
(Lemma~\ref{sp:lem:eg}).

\roomfor{18\baselineskip}
\begin{samepage}
\subsection{One choice of neighbour for two extensions}\label{sec:shared}
Deleting a leaf or a three and lowering a maximum may leave a
nonplanaric list. Table~\ref{sp:tab:leaf} gives five cases in which
lowering a different entry works for both deletions. In each row,
raising one entry in either outside column gives the middle list. The left column
is an obstruction. Each right-hand list is graphic by
Lemma~\ref{sp:lem:eg} and falls outside the exceptions for its core
size. Thus, once the leaf-free case of that size is proved, attaching
a leaf or inserting a three at the vertex lowered in the last column realizes the
middle list with that extra entry.

\begin{center}
\tablecaption{Two choices of the entry to lower. Within each row,
all three lists have the same number of core vertices.}\label{sp:tab:leaf}
\begin{tabular}{@{}lll@{}}
\toprule
Lower a maximum & Before lowering & Lower another entry\\
\midrule
$(5,4^4,3)$ & $(5^2,4^3,3)$ & $(5^2,4^2,3^2)$\\
$(5^5,3,2^2)$ & $(6,5^4,3,2^2)$ & $(6,5^3,4,3,2^2)$\\
\midrule
$(4^7)$ & $(5,4^6)$ & $(5,4^5,3)$\\
$(6,5^2,3^4)$ & $(6^2,5,3^4)$ & $(6^2,4,3^4)$\\
$(6^3,3^4,2)$ & $(7,6^2,3^4,2)$ & $(7,6,5,3^4,2)$\\
\bottomrule
\end{tabular}
\end{center}
\end{samepage}
For instance, the double fan $K_2\vee P_4$ in the first row has
two cubic endpoints. Choosing either endpoint gives both
$(5^2,4^3,3,1)$ and $(5^2,4^3,3^2)$. The induction in the appendix
uses only the first two rows at seven core vertices and the last
three at eight, so the required smaller cases are available.

%% file: boundary-leaves.tex
\subsection{Restoring the leaves}\label{sp:sec:leaves}

To control the possible predecessors of an exception, we always
lower a largest entry when deleting a leaf. The following switch
justifies this choice even if a particular realization attaches
the leaf elsewhere.

\begin{lemma}\label{sp:lem:leaf}
Suppose a positive graphic sequence contains a one and its maximum entry
is at least three. Delete a one, lower a maximum entry by one and reorder.
The resulting positive sequence is graphic. If it is planaric, so is the
original sequence.
\end{lemma}
\begin{proof}
In a realization let the chosen leaf $z$ have neighbour $u$, and choose a
vertex $v$ of maximum degree. If $u\ne v$, then $\deg(v)\ge\deg(u)$ and
$|N(v)\setminus\{u\}|>|N(u)\setminus\{v,z\}|$. There is thus a
$w\in N(v)\setminus\{u\}$ adjacent to neither $u$ nor $z$, with $w\ne z$.
Replace $zu,vw$ by $zv,uw$. The degrees are unchanged and $z$ can now be
deleted. In the reverse construction a leaf can always be attached to the
prescribed vertex in a planar embedding.
\end{proof}

\begin{proof}[Proof of Theorem~\ref{sp:thm:first}]
For $j\ge2$ the conclusion is due to Bar-Noy et al.~\cite[Theorem~2]{bn}, and
since the sum is even it remains to consider $j=1$. We induct on $\ell$. For
$\ell=0$, Propositions~\ref{sp:prop:small} and~\ref{sp:prop:large} give the
unique exception $(4^5,2)$. Take $\ell>0$. If the maximum degree is at most
two, every realization is planar. Otherwise Lemma~\ref{sp:lem:leaf} gives a
graphic residual with $\ell-1$ leaves and the same $j$, since $(n,S,\ell)$
becomes $(n-1,S-2,\ell-1)$. By induction we can attach the deleted leaf unless
the residual is $(4^5,2)$. The only entry we could raise to recover the
deleted maximum is a four, so the original list is $(5,4^4,2,1)$. To realize
it, delete an edge $uv$ from $K_4$ and draw the resulting graph with all
vertices on the outer face. Attach a leaf $x$ to $u$
in that face, cone the resulting outerplane graph, and then attach a new leaf
to $v$. The cone vertex has degree five, the four original vertices have
degree four and $x$ has degree two, as required.
\end{proof}

\begin{proof}[Proof of Theorem~\ref{sp:thm:next}]
The induction on $\ell$ runs as for Theorem~\ref{sp:thm:first}, but now
several leaf-free exceptions can be reached by deleting a leaf, and we must see
which of them persist. Propositions~\ref{sp:prop:small}
and~\ref{sp:prop:large} give the base case $\ell=0$. For every $\ell$,
\eqref{eq:core-cut} settles all five-core lists and the six-core lists with
exactly three threes. Outside these cases take $\ell>0$. Since
$H=4p+2t+\ell>4p$, a maximum entry is at least five, and
Lemma~\ref{sp:lem:leaf} thus preserves $j=0$, $p$, $t$ and the number of
threes. If the residual is planaric, attaching the leaf finishes the
construction. Otherwise the residual must be among the exceptions of
Theorem~\ref{sp:thm:next} left after the two cut obstructions.

For $\ell=1$ let $D$ be the maximum of the leaf-free residual.
To recover the original maximum we can raise only a $D$ or a $D-1$.
Of the six remaining exceptions, only $(5,4^4,3)$ and $(6,5^2,3^4)$
contain both values. Thus there are eight predecessors up to order.
Five have a nonuniversal maximum and appear, with the leaf omitted,
in the middle column of
Table~\ref{sp:tab:leaf}. Each admits the alternative neighbour in
the last column. The other three, again omitting the leaf, are
\[
 (6,4^4,3),\qquad (7,4^5,2),\qquad (7,5^2,3^4).
\]
In each the raised entry is universal and forces the attachment.
For $\ell\ge2$ the residual still has a leaf, so by induction it belongs to one of
these families. Its universal vertex exceeds every other degree by at least
two, so only that entry can be raised to recover a maximum, giving the next
member of the same family. Conversely, every member is graphic by attaching
leaves to the maximum of its leaf-free endpoint. In every realization the
maximum is universal, so deleting its leaves recovers that endpoint, and its
nonplanarity rules out a planar realization of the entire family.
\end{proof}

%% file: spectrum-statement.tex
\begin{proposition}\label{prop:compact-spectrum}
For each $p\ge4$, every integer $m$ from $0$ to $\lfloor(p-4)/2\rfloor$
occurs as $T(h)$ for a graphic list $h$ of length $p$, minimum degree at
least three and sum $6p-12$. With $q=2m+4$ and $k=p-q$, one may take
\[
 h=\bigl((p-1)^2,q-1,4^k,3^{q-3}\bigr).
\]
\end{proposition}

%% file: spectrum-proof.tex
\begin{proof}[Proof of Proposition~\ref{prop:compact-spectrum}]
Let $A,B,C$ correspond to the first three entries in the displayed list.
At most three edges join them, so at least $2(p-1)+(q-1)-6=2p+q-9$ edges
cross their cut in any planar realization of $(h,2^t)$. The bipartite
planar bound gives $2p+q-9\le2(p+t)-4$, hence $t\ge\lceil(q-5)/2\rceil=m$.

Start with $K_4$ on $A,B,C,u$. Inside the face $ABC$ draw $m$ internally
disjoint two-edge paths along each side. List the internal vertices of
the $AB$ strip from the edge $AB$ inwards, followed by those of the $BC$
strip from the centre outwards. Pair the first vertex with the second, the
third with the fourth, and so on. Join the vertices of each pair.
Each pair lies in a quadrilateral, except that for odd $m$ the two
innermost vertices pair across the central face (Figure~\ref{fig:strips}(a)).
We now have $2m$ new cubic vertices and $m$ twos along $CA$. Each corner
has degree $3+2m=q-1$.

Stack $k$ vertices starting in the face $ABu$, each time using the new
face at $AB$ (Figure~\ref{fig:strips}(b)). Each insertion raises the
degrees of $A$ and $B$ by one, turns the preceding cubic vertex into a
four and adds a new cubic vertex. This realizes $(h,2^m)$.

\input{strips-fig}

To realize $h$ alone, join the triangle $ABC$ to $q-3$ independent
vertices. Starting at one of them, extend a path by $k$ vertices and
join each new vertex to $A$ and $B$.
\end{proof}

For the symmetric list $g_p$ from Section~\ref{sec:extremal-question}, we
have $T(g_p)=\lceil(p-5)/2\rceil$ for every $p\ge8$. Even orders follow by
taking $k=0$. For odd $p=2m+5$ the cut still gives $t\ge m$.
Before pairing the strip vertices, place a new vertex in the central
face and join it to $A,B,C$. Within the strips there are
$3\lfloor m/2\rfloor\ge m$ disjoint consecutive pairs since $m\ge2$, and
joining any $m$ pairs in their quadrilaterals leaves $m$ twos and gives each
corner degree $4+2m=p-1$.

%% file: strips-fig.tex
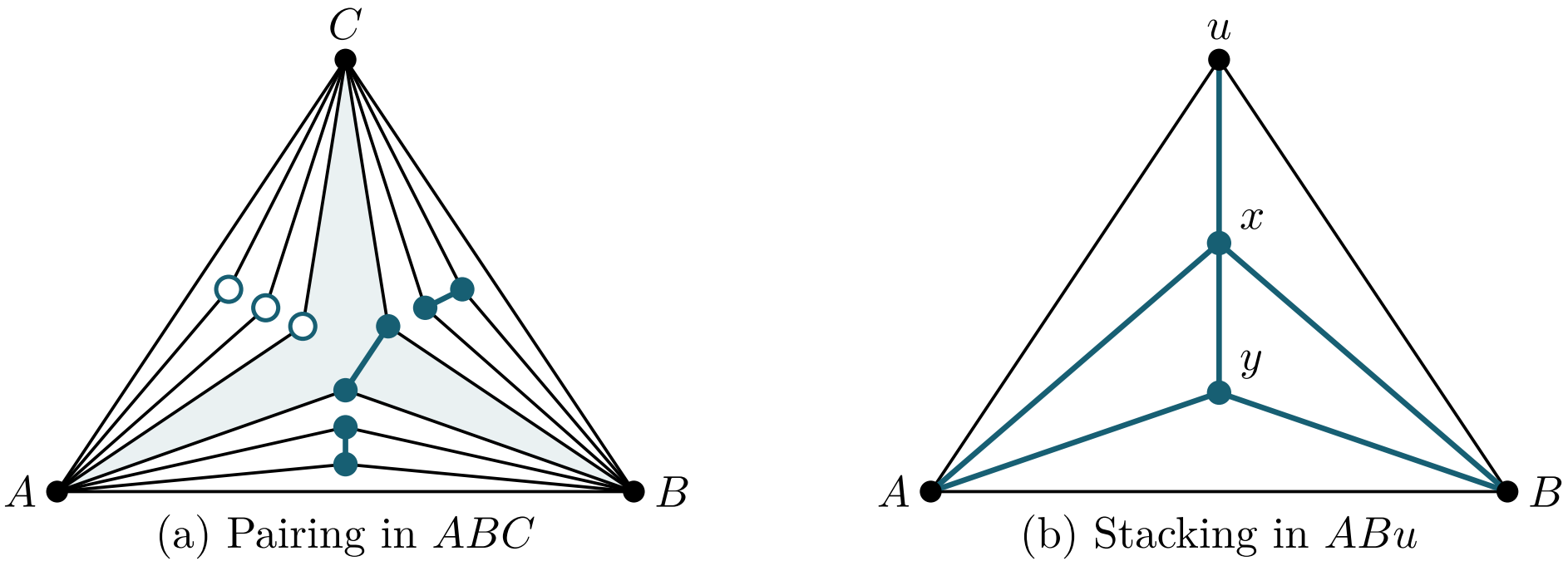
\begin{figure}[!htbp]
\centering
\tikzset{
  edgeplus/.style={accent,line width=1.25pt},
  anchorpoint/.style={circle,fill=black,inner sep=1.75pt},
  kept/.style={circle,draw=accent,line width=.95pt,fill=white,inner sep=2.0pt},
  gain/.style={circle,fill=accent,inner sep=1.95pt},
  lab/.style={font=\small}}
\begin{tikzpicture}[line width=.7pt,line join=round,line cap=round,
  every label/.style={font=\small,inner sep=1.5pt},x=.74cm,y=.64cm]
\begin{scope}
  \coordinate (A) at (0,0); \coordinate (B) at (6.2,0); \coordinate (C) at (3.1,5.37);
  \draw (A)--(B)--(C)--cycle;
  \foreach \j/\d in {1/.34,2/.80,3/1.26}{
    \coordinate (a\j) at (3.1,\d);
    \coordinate (b\j) at ({4.65-.866*\d},{2.685-.5*\d});
    \coordinate (c\j) at ({1.55+.866*\d},{2.685-.5*\d});
  }
  \fill[accent!9] (A)--(a3)--(B)--(b3)--(C)--(c3)--cycle;
  \foreach \j in {1,2,3}{
    \draw (A)--(a\j)--(B)--(b\j)--(C)--(c\j)--cycle;
  }
  \draw[edgeplus] (a1)--(a2) (b1)--(b2) (a3)--(b3);
  \foreach \j in {1,2,3}{
    \node[gain] at (a\j) {}; \node[gain] at (b\j) {};
    \node[kept] at (c\j) {};
  }
  \foreach \p/\ang in {A/180,B/0,C/90} \node[anchorpoint,label={\ang:$\p$}] at (\p) {};
  \node[lab] at (3.1,-.56) {(a) Pairing in $ABC$};
\end{scope}
\begin{scope}[xshift=6.95cm]
  \coordinate (A) at (0,0); \coordinate (B) at (6.2,0); \coordinate (u) at (3.1,5.37);
  \coordinate (x) at (3.1,3.09); \coordinate (y) at (3.1,1.23);
  \draw (A)--(B)--(u)--cycle;
  \draw[edgeplus] (A)--(x)--(B) (u)--(x);
  \draw[edgeplus] (A)--(y)--(B) (x)--(y);
  \foreach \p/\ang in {A/180,B/0,u/90} \node[anchorpoint,label={\ang:$\p$}] at (\p) {};
  \foreach \p in {x,y} \node[gain,label={26:$\p$}] at (\p) {};
  \node[lab] at (3.1,-.56) {(b) Stacking in $ABu$};
\end{scope}
\end{tikzpicture}
\caption{Two faces of the initial $K_4$ in Proposition~\ref{prop:compact-spectrum},
with $m=3$ and $k=2$. In (a) the innermost vertices on $AB$ and $BC$ are
paired across the shaded face. Open circles mark the three twos. In (b) $u$ and
$x$ become fours. The final list is $(11^2,9,4^2,3^7,2^3)$.}
\label{fig:strips}
\end{figure}

%% file: nine.tex
\subsection{The additional maximizer at order nine}
The three largest entries of $(6^5,3^4)$ do not give the required
lower bound. Here the obstruction comes from all five sixes.

\begin{proposition}\label{prop:nine-tie}
At order nine, $(6^5,3^4)$ has the same value of $T$ as $g_9$ and $h'_9$.
\end{proposition}
\begin{proof}
The list $h=(6^5,3^4)$ is graphic by Section~\ref{sec:maximal}.
We can see the two required twos directly on a triangular bipyramid
with equator $ABC$ and poles $D,E$. Beside each of $DA$ and $EB$
draw two paths of length two and join their middle vertices, as in
Figure~\ref{fig:units}(c). The four new vertices are cubic, $A,B$
now have degree six, and $D,E$ have degree five. A two-edge path
beside each of $DC$ and $EC$ brings all five original degrees to six.

Suppose instead that $(h,2)$ has a planar realization. The five vertices of
degree six have degree sum $30$, while the other five have sum $14$.
Hence the former span at least $(30-14)/2=8$ edges, leaving at most
two missing edges of a $K_5$.

The endpoints of each missing edge have at least three neighbours
apiece among the other five vertices. They therefore have a common
neighbour there. If two missing edges share an endpoint, that endpoint
has at least four outside neighbours, giving at least two choices for
each common neighbour. If the missing edges are disjoint, a common
neighbour serving both would have degree at least four, which is
impossible outside the five vertices. Thus the missing edges can be
replaced by internally disjoint paths of length two. This gives a
subdivision of $K_5$, a contradiction. A realization with no added
two would give one with a single two by subdivision, so $T(h)=2$.
\end{proof}

%% file: high-vertices.tex
\subsection{Where the factor one half comes from}\label{sec:half}

Let $a,b,c$ count the threes, fours and fives in $h$, and put
$z=p-a-b-c$. We call the $z$ vertices of degree at least six \emph{high}.
Suppose first that $z\ge3$. A triangulation on the high vertices
would supply $6z-12$ incidences. Subtracting these from the prescribed
degree sum leaves a total residual degree of
\[
 (6p-12)-3a-4b-5c-(6z-12)=3a+2b+c.
\]
A suitable triangulation must respect the prescribed degree
at each vertex. A \emph{unit} on an edge $uv$ increases the degrees of $u$ and $v$
by one each. A new two joined to $u$ and $v$ supplies one unit. We can
often use the threes and fours in $h$ instead.

If $uxy$ and $vxy$ are faces, replace $xy$ by a
path and join every internal vertex to $u,v$. Each internal vertex supplies a
unit and has degree four. Alternatively, draw two paths of length two beside
$uv$ and join their internal vertices. These two threes supply two units, or
one if we also remove $uv$ (Figure~\ref{fig:units}).

\input{budget-fig}

If all fours and threes could be used at this rate, the number of twos still
needed would be
\[
 \tfrac12(3a+2b+c)-b-a=\tfrac12(a+c)\le p/2.
\]
Several restrictions prevent us from using this estimate directly.
The insertions of fours must use disjoint pairs of faces, and each
pair of threes needs two units on a common edge to give the full saving.
There is also a limit to what pairing can achieve. Each unit at the
largest vertex uses up an incidence elsewhere, so we may run out of
partners before that vertex reaches its prescribed degree.

We keep unpaired threes and fives in the initial graph, which we
call the \emph{skeleton}. Write
\[
 a=2x+\alpha,\quad c=2y+\gamma,\quad
 \alpha,\gamma\in\{0,1\},\qquad N=z+\alpha+\gamma .
\]
The $N$ targets on the skeleton have even sum $H_{\rm sk}$. Thus
\begin{equation}\label{eq:sharp-data}
 \sigma:=p-2x=N+b+2y,\qquad H_{\rm sk}=6N-12+6x+2b+2y .
\end{equation}
We seek $G(p)=\lfloor(p-6)/2\rfloor=x+\lfloor(\sigma-6)/2\rfloor$
twos. When $\sigma\ge6$, a construction costing $x$ twos settles the
question. When $\sigma\le5$, we must save at least one more two.
This is where both infinite families of maximizers occur.

%% file: budget-fig.tex
\begin{figure}[htbp]
\centering
\begin{tikzpicture}[x=1cm,y=1cm,line join=round,line width=.7pt,
  highpoint/.style={circle,fill=black,inner sep=1.7pt},
  lowpoint/.style={circle,fill=white,draw=accent,line width=.95pt,inner sep=2.05pt},
  every node/.style={font=\small}]
  \foreach \offset/\stage in {0/1,4.3/2}{
    \begin{scope}[xshift=\offset cm]
      \coordinate (u) at (0,.88); \coordinate (v) at (0,-.88);
      \coordinate (x) at (-1.28,0); \coordinate (y) at (1.28,0);
      \fill[accent!7] (u)--(x)--(v)--(y)--cycle;
      \draw (u)--(x)--(v)--(y)--cycle;
      \draw (u) .. controls (2.55,1.20) and (2.55,-1.20) .. (v);
      \ifnum\stage=1
        \draw[dashed,accent,thick] (x)--(y);
        \node at (.25,-1.65) {(a) Before};
      \else
        \draw[accent,thick] (x)--(y);
        \foreach \t in {-.68,0,.68}{
          \draw[accent,thick] (u)--(\t,0)--(v);
          \node[lowpoint] at (\t,0) {};
        }
        \node at (.25,-1.65) {(b) Gain $3$};
      \fi
      \foreach \t/\pos in {u/above,v/below,x/left,y/right}
        \node[highpoint,label=\pos:$\t$] at (\t) {};
    \end{scope}}
  \foreach \offset/\stage in {7.65/3,10.55/4}{
    \begin{scope}[xshift=\offset cm]
      \coordinate (u) at (0,.88); \coordinate (v) at (0,-.88);
      \ifnum\stage=3
        \draw (u)--(v);
        \node at (.72,-1.65) {(c) Gain $2$};
      \else
        \node at (.72,-1.65) {(d) Gain $1$};
      \fi
      \draw[accent,thick] (u)--(.60,0)--(v) (u)--(1.5,0)--(v) (.60,0)--(1.5,0);
      \node[lowpoint] at (.60,0) {}; \node[lowpoint] at (1.5,0) {};
      \node[highpoint,label=above:$u$] at (u) {};
      \node[highpoint,label=below:$v$] at (v) {};
    \end{scope}}
\end{tikzpicture}
\caption{Supplying units with fours and with threes. Each gain is the
increase in degree at \emph{each} of $u,v$. In (a)--(b) the edge $uv$ stays
outside the two faces, and replacing $xy$ by a path gives three new vertices
of degree four. In (c)--(d) the two new vertices are cubic, and removing $uv$
lowers the gain by one.}
\label{fig:units}
\end{figure}
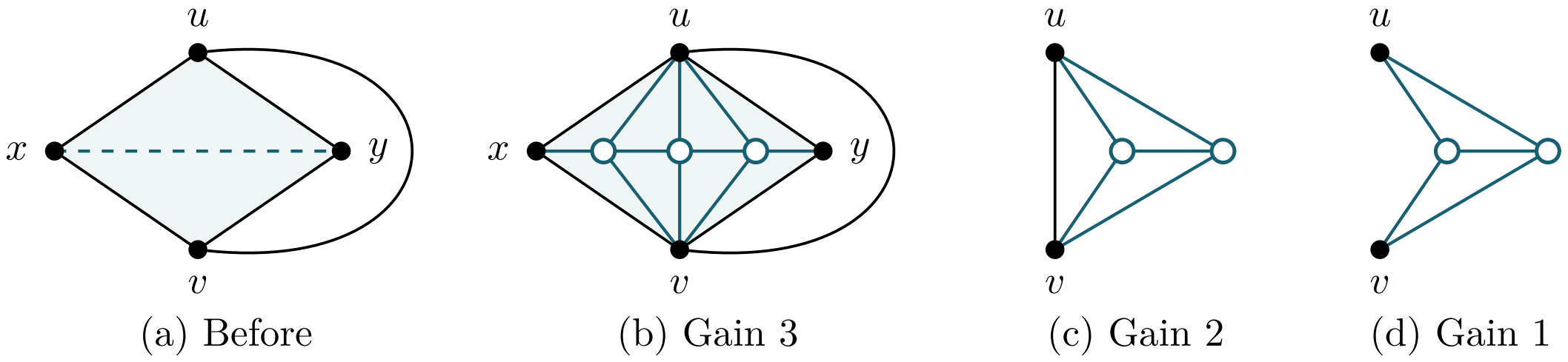

%% file: narrow.tex
\subsection{At most five places outside the cubic pairs}
We first treat $\sigma\le5$. The example $(6^5,3^4)$ at order
nine has this property. From order ten onwards the parity
of the noncubic residuals suffices to decide the question.

\begin{lemma}\label{lem:narrow-all}
If $p\ge10$ and $\sigma\le5$, then $T(h)\le G(p)$ unless
$h=g_p$ or $p$ is odd and $h=h'_p$.
\end{lemma}
\begin{proof}
There are $R=p-a\le\sigma$ noncubic targets. Their sum satisfies
\[
  3p+3R-12\le R(p-1),
\]
so $R\ge3$, with $R=3$ giving $g_p$. For $R=4$ at odd order,
if the smallest target is four, the other three sum to $3(p-1)-1$.
This gives $h'_p$.

In the remaining cases let $r=G(p)\ge2$. The noncubic vertices
are labelled $A,B,C,D$ and possibly $E$ in nonincreasing order
of target degree. For $R=4$ the base graph is a tetrahedron, and
for $R=5$ it is a triangular bipyramid with poles $D,E$. Inserting
a cubic vertex in each indicated face gives the following degrees
on the original vertices.
\begin{center}
\begin{tabular}{@{}clll@{}}
\toprule
$R$ & Order & Faces & Degrees\\
\midrule
$4$ & $2r+6$ & $ABC,ABD$ & $5,5,4,4$\\
$4$ & $2r+7$ & $ABC,ABD,ACD$ & $6,5,5,5$\\
$5$ & $2r+7$ & $ABD,ABE$ & $6,6,4,4,4$\\
\bottomrule
\end{tabular}
\end{center}
When $R=5$, the identity $\sigma=R+\alpha\le5$ forces
$\alpha=0$, so $p=2x+5$ is odd. This explains the absence of an
even-order row for five targets.

The degrees in the table fit the targets. In the first row a second target at
most four would give a total at most $p-1+12<3p$. In the second
row all targets are at least five and their sum exceeds $20$.
In the last row a second target at most five would give a total
at most $p-1+20<3p+3$.

There remain $2r$ threes and a total residual degree of $6r$.
A single unit on an original edge adds a two-edge path beside it.
A double unit adds two such paths and joins their middle vertices,
using two threes. Both operations preserve the original edge, so
they can be repeated in a face incident with it. Thus $r$ units
of each type suffice if we can distribute their incidences correctly.

Group the vertices into four blocks, combining $D,E$ when both are
present. Every two vertices in distinct blocks are adjacent.
Write $d_i$ for the residual sum and $o_i$ for the number of odd
residuals in block $i$. We need two bounds on the $d_i$.
For a singleton, subtracting the degree in the table from the cap
$p-1$ gives $d_i\le2r+1$ except for $C$ in the last row.
There the five targets sum to $3p+3=6r+24$. The first three are
at least the target at $C$, and $D,E$ each need at least four, so
$3\deg_{\rm target}(C)\le6r+24-8$. Thus the target at $C$ is at
most $2r+5$, leaving at most $2r+1$ after subtracting four.
For the combined block we have
\[
 d_4\le \left\lfloor 2(6r+24)/5\right\rfloor-8\le3r
\]
since $D,E$ have the two smallest targets.

By Lemma~\ref{sp:lem:multipartite}, the $2r$ incidences of each
type can be paired across blocks if no block receives more than $r$.
With $s_i$ single incidences the block needs $(d_i-s_i)/2$ double
incidences. We therefore seek
\[
 \max\{o_i,d_i-2r\}\le s_i\le\min\{d_i,r\},\qquad
 s_i\equiv d_i\pmod2,\qquad \sum_{i=1}^4 s_i=2r .
\]
Each lower endpoint has the required parity and lies in the interval
since $o_i\le2\le r$ and $d_i\le3r$. The first three lower endpoints
are at most one each, so the sum is even and at most $3+r$, hence
at most $2r$ even for $r=2$.

Let $u_i$ be the greatest permitted value in the interval.
Since $u_i\in\{d_i,r,r-1\}$ and $d_i\le3r$, a positive excess
$d_i-3u_i$ requires $u_i=r-1$. The excess is even and at most
three, so it equals two and $d_i=3r-1$. At most two blocks can
have this size since $\sum_i d_i=6r$ and $r\ge2$. Thus the total
excess is at most four, giving $3\sum_i u_i\ge6r-4$.
As $\sum_i u_i$ is even, it is at least $2r$.
Increasing the lower endpoints in steps of two now gives the desired
$s_i$. Inside a combined block, each odd residual receives one single
incidence first. The remaining single incidences fit in pairs because
$d_i-o_i\ge s_i-o_i$ and both sides are even. Double incidences fill
the rest. Pairing each type across blocks completes the realization
with exactly $r$ twos.
\end{proof}

\subsection{One vertex on the skeleton}
For the rest of the construction assume $p\ge16$. In particular
$6p-12>5p$, so there is a high vertex. A single high vertex
with no unpaired three or five admits a direct construction.
\begin{lemma}\label{lem:one-all}
If $p\ge16$ and $N=1$, then $T(h)\le4\le G(p)$.
\end{lemma}
\begin{proof}
The identity
$N=1$ therefore leaves just one such target $A$, with $a=2x$ and
$c=2y$. The degree sum and the bound $A\le p-1$ give
\[
 e=p-1-A=6-2a-b\ge0 .
\]
In particular $a\in\{0,2\}$ and $A\ge p-7\ge9$.

The square of a path on $A$ vertices has an outerplane drawing
formed by its consecutive triangles. Coning its outer face gives a
vertex of degree $A$. The two end triangles are disjoint. At either
end the last three vertices, numbered $1,2,3$ towards the tip,
have degrees $5,4,3$. All other path vertices have degree five.

The remaining $e$ vertices need no edge to the apex.
We extend one end by $\lfloor e/2\rfloor$ vertices and the other by
$\lceil e/2\rceil$. Each new vertex receives the next local label and
is joined to the corners of the face formed by the latest three
vertices at that end. After $k$
insertions the local degrees in order are $(6^k,5,4,3)$.
The table gives the adjustments at each end. Here $ij$ denotes
the edge between local vertices $i,j$, and doubling it means
drawing a two-edge path beside it.
\begin{center}
\begin{tabular}{@{}ccccc@{}}
\toprule
$a$ & $k$ & Deleted edges & Doubled edges & Resulting degrees\\
\midrule
$0$ & $0$ & $12$ & $23$ & $4^3$\\
$0$ & $1$ & $13$ & $34$ & $5^2,4^2$\\
$0$ & $2$ & $12$ & $45$ & $5^4,4$\\
$0$ & $3$ & $12,34$ & $46,56$ & $5^6$\\
$2$ & $0$ & --- & --- & $5,4,3$\\
$2$ & $1$ & $12$ & $23$ & $5^3,3$\\
\bottomrule
\end{tabular}
\end{center}
These rows cover both ends since $k\le3-a$. Each end contributes
$a/2$ threes and $3-a-k$ fours. Together they give $a$ threes
and $6-2a-e=b$ fours, with all other targets off the apex equal
to five. The apex keeps its degree and at most four twos are added.
\end{proof}

%% file: exact-maximum.tex
\subsection{Distributing units on the skeleton}
We first decide which edges of the skeleton need extra units.
Call such an edge \emph{loaded}. To supply units on $uv$ with fours
as in Figure~\ref{fig:units}(b), we assign it two faces $uij,vij$
with $ij$ unloaded. No two assignments may share a face.
The last column bounds the number of loaded edges left
without a face pair.

\begin{samepage}
\begin{lemma}\label{lem:sharp-allocation}
For $N\ge2$ put $\eta=\mathbf1_{N=2}$. There is a plane skeleton on
the $N$ chosen vertices, with $3N-6+\eta$ edges, and an assignment of
$U$ units leaving only a residual degree $2d$ at one vertex $v$, where
\[
 U=3x+b+y-d-\eta,\qquad 0\le d\le\max(0,y-x+\eta).
\]
If $d>0$, every loaded edge meets $v$. The following bounds hold.
\begin{center}
\begin{tabular}{@{}lrr@{}}
\toprule
Case & Loaded edges & Loaded edges without a face pair\\
\midrule
$2\le N\le4,\ d=0$ & $N$ & $N$\\
$2\le N\le4,\ d>0$ & $N-1$ & $N-1$\\
$N\ge5,\ d=0$ & $N+1$ & $6$\\
$N\ge5,\ d>0$ & $N-1$ & $3$\\
\bottomrule
\end{tabular}
\end{center}
\end{lemma}
\end{samepage}
\begin{proof}
Put a largest target $A$ at $v$. For $2\le N\le4$ take $K_N$.
If $A-(N-1)$ exceeds the sum of the other residual degrees, pair
every other incidence with one at $v$. This leaves an even difference
$2d$ at $v$ and gives $U+2d=A-(N-1)$.
Otherwise use the circle pairing of Lemma~\ref{sp:lem:multipartite}.
It uses at most $N$ edges. No face pair is needed.

For $N\ge5$, write $r=N-1$. We vary the number of neighbours
of $v$ until the other vertices have enough residual degree to
supply all the required incidences at $v$. The chosen three and five, when present, come first in
that order among $1,\ldots,r$, followed by the remaining targets
in decreasing order. If $X_i$ is the target at $i$ minus six, then
$X_3\ge\cdots\ge X_r\ge0$.

For $3\le q\le r$, start with the tetrahedron on $v,1,2,3$.
Join each successive vertex $k$ to the corners of $(v,k-2,k-1)$
for $4\le k\le q$ and of $(k-3,k-2,k-1)$ for $q<k\le r$.
Reserve two units on $(r-1,r)$ and one on $(r-2,r)$.

To see what remains to be filled, start at $q=3$. The skeleton
is the cube of the path $v,1,\ldots,r$. Vertex $i$ has degree
$\min\{i,3\}+\min\{r-i,3\}$. The reservations supply the missing
$1,2,3$ incidences at $r-2,r-1,r$, respectively, leaving degrees
$4,5,6,\ldots,6$ on the numbered vertices. Increasing $q$ to $q+1$
replaces just the edge $(q-2,q+1)$ by $(v,q+1)$
(Figure~\ref{fig:allocation}). Thus the residual degrees are
\[
 A-q \text{ at }v,\qquad
 X_i+2\mathbf1_{i=1}+\mathbf1_{i=2}+\mathbf1_{i\le q-3}
 \text{ at }i .
\]
A three at position $1$ has $X_1=-3$ and needs the last indicator
to equal one. A five at either of the first two positions is already
covered by the first two corrections. We therefore begin
at $q_0=4$ if a three is present and at $q_0=3$ otherwise.

We fill the tail from right to left. Set $g_{r+1}=0$ and
$g_i=X_i-g_{i+1}$ for $i=r,\ldots,3$. Since
$X_3\ge\cdots\ge X_r\ge0$, backward induction gives $0\le g_i\le X_i$.
In particular $g_q\le X_{q-1}$ for $q\ge4$. Assigning $g_i$ units
to $(i-1,i)$ for $i>q$ leaves $g_q$ at $q$ and fills all later
vertices. Let $F_q$ be the excess of the residual sum at the numbered
vertices over the residual at $v$. This difference is even. Using
$X_{q-1}=g_{q-1}+g_q$ for the second identity gives
\[
 F_q=\sum_{i<q}X_i+g_q+2q-A,\qquad
 F_q-F_{q-1}=2g_q+2\quad(q>q_0).
\]

We seek the first $q$ with $F_q\ge0$, when each remaining incidence
at $v$ has a partner. If $F_{q_0}\ge0$, the four residuals to pair are
$(A-3,X_1+2,X_2+1,g_3)$ for $q_0=3$ and
$(A-4,X_2+1,X_3,g_4)$ for $q_0=4$. In the latter case vertex 1 is
already full. The four active vertices span a tetrahedron in
either case and the first residual is largest. Thus $F_{q_0}\ge0$
permits the circle pairing.

If the first crossing occurs later,
$F_{q-1}\le-2$ gives $0\le F_q/2\le g_q\le X_{q-1}$. Placing
$F_q/2$ units on $(q-1,q)$ leaves nonnegative numbered residuals
of sum $A-q$, which the spokes to $v$ now absorb exactly.

If $F_r<0$, even the last choice $q=r$ leaves too few incidences
to pair with those at $v$. We can recover two incidences for each
reserved unit we cancel. Cancelling $\min(3,-F_r/2)$ such units
and pairing all numbered incidences with $v$ therefore leaves
a positive residual only when all three reservations have gone.
In that case every loaded edge is a spoke.

In all cases $2U+2d=H_{\rm sk}-2(3N-6+\eta)$, giving the stated
value of $U$. Whenever $d>0$, the spoke construction gives
$U+2d=A-(N-1)\le p-N=2x+b+2y$, hence $d\le y-x+\eta$.

To count the loaded edges for $N\ge5$, the initial pairing uses
at most four edges and a later crossing uses at most $q$ spokes
and $(q-1,q)$. Either way there are at most $q+1$ edges before
counting the $r-q$ tail edges and the two reserved edges. If the
tail is nonempty, its last edge is already reserved. For $q=r$,
either $(q-1,q)$ is counted twice or we use at most $r$ edges
before the reservations. Thus the total is at most $r+2=N+1$.

\roomfor{11\baselineskip}
The faces for each replacement can be read directly from the
insertion order. For $q+1\le i\le r-1$ the tail edge $(i-1,i)$
uses the two faces on $(i-2,i+1)$ with opposite vertices $i-1,i$.
For the initial pairing this suffices, since only the four possible
pairing edges and two reserved edges remain. Otherwise a spoke
$(v,i)$ with $2\le i\le q-2$ uses both faces on $(i-1,i+1)$,
opposite $v,i$. These pairs are disjoint in faces since the largest
numbered label is $i+1$ in each pair and the two index ranges are
disjoint. The replaced edges have span three in the tail or span
two ending before $q$, and carry no units. This leaves only the
spokes at $1,q-1,q$, the edge $(q-1,q)$ and the two reserved edges
without a pair. For $d>0$ only the three spokes can occur.
\end{proof}

\begin{samepage}
\noindent\textit{Example.} For $(13,9,8,7,7,6)$, Figure~\ref{fig:allocation} shows the two
successive choices of $q$. Working backwards gives
$g_5=0$, $g_4=1$ and $g_3=0$, so $F_3=-2$ and $F_4=2$. At $q=4$
the four numbered neighbours still need $6,3,1,1$ incidences against
nine at $v$. One unit on $(3,4)$ balances the two sides. Six units
on $(v,1)$ and three on $(v,2)$ then finish the assignment.

\end{samepage}
\input{allocation-fig}

%% file: allocation-fig.tex
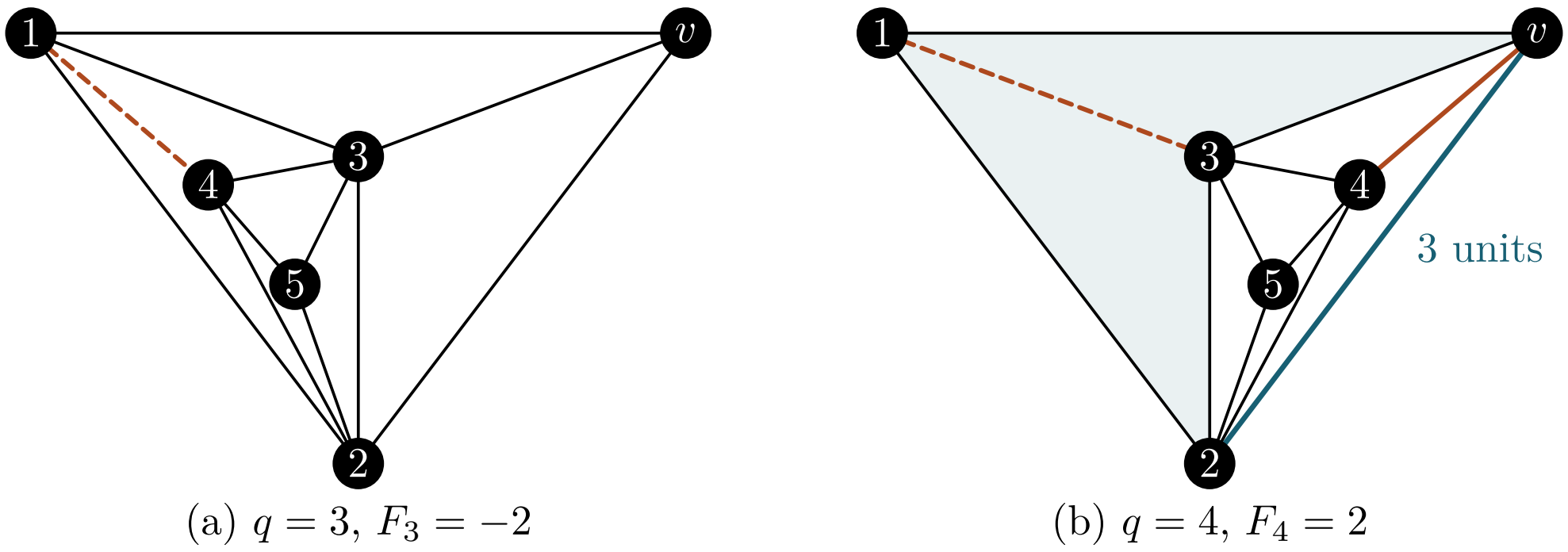
\begin{figure}[!htbp]
\centering
\tikzset{
  edgeplus/.style={accent,line width=1.25pt},
  edgeout/.style={warm,densely dashed,line width=1.1pt},
  num/.style={circle,fill=black,text=white,font=\small,inner sep=.30pt,minimum size=12.2pt},
  lab/.style={font=\small}}
\begin{tikzpicture}[line width=.7pt,line join=round,line cap=round,
  every label/.style={font=\small,inner sep=1.5pt},x=.86cm,y=.74cm]
\foreach \st/\off in {3/0,4/7.10}{
 \begin{scope}[xshift=\off cm]
  \coordinate (1) at (0,4.85); \coordinate (v) at (6.35,4.85);
  \coordinate (2) at (3.175,0); \coordinate (3) at (3.175,3.46);
  \ifnum\st=3
    \coordinate (4) at (1.72,3.14); \coordinate (5) at (2.56,2.02);
  \else
    \coordinate (4) at (4.63,3.14); \coordinate (5) at (3.79,2.02);
    \fill[accent!9] (v)--(1)--(2)--(3)--cycle;
  \fi
  \draw (1)--(v)--(2)--cycle (v)--(3)--(2) (2)--(4)--(3)
        (2)--(5)--(3) (4)--(5);
  \ifnum\st=3
    \draw (1)--(3);
    \draw[edgeout] (1)--(4);
    \node[lab] at (3.175,-.68) {(a) $q=3$, $F_3=-2$};
  \else
    \draw[edgeout] (1)--(3);
    \draw[warm,line width=1.1pt] (v)--(4);
    \draw[edgeplus] (v)--(2) node[midway,right=6pt,font=\small,accent]{3 units};
    \node[lab] at (3.175,-.68) {(b) $q=4$, $F_4=2$};
  \fi
  \foreach \p in {v,1,2,3,4,5} \node[num] at (\p) {$\p$};
 \end{scope}}
\end{tikzpicture}
\caption{The choice of $q$ in Lemma~\ref{lem:sharp-allocation} for $(13,9,8,7,7,6)$.
Increasing $q$ replaces $(1,4)$ by $(v,4)$. In (b) the shaded faces share the
dashed edge $(1,3)$. Inserting three fours there supplies three units on
$(v,2)$ as in Figure~\ref{fig:units}(b).}
\label{fig:allocation}
\end{figure}

%% file: budget-proof.tex
\subsection{Covering the loaded edges}\label{sec:cover-edges}
\begin{figure}[!htbp]
\centering
\begin{tikzpicture}[x=1.18cm,y=.91cm,
  dot/.style={circle,minimum size=14pt,inner sep=1pt,draw=accent,line width=.8pt,fill=white,font=\small}]
\coordinate (u) at (0,1.5);
\coordinate (v) at (0,-1.5);
\draw (u) .. controls (-4.85,1.65) and (-4.85,-1.65) .. (v);
\foreach \i in {1,...,5}{
  \coordinate (w\i) at ({(\i-3)*1.47},0);
  \draw (u)--(w\i)--(v);
}
\draw[accent,very thick] (w1)--(w5);
\draw[warm,thick] (w3)--(.51,.59) node[dot,draw=warm] {2}--(w4);
\foreach \i/\n in {1/3,2/4,3/5,4/5,5/3}{\node[dot] at (w\i){\n};}
\node[dot,draw=black,fill=black,text=white] at (u){$u$};
\node[dot,draw=black,fill=black,text=white] at (v){$v$};
\end{tikzpicture}
\caption{A strip supplying five units on $uv$. The extra two raises the
two adjacent internal degrees from four to five.}\label{fig:mixed}
\end{figure}
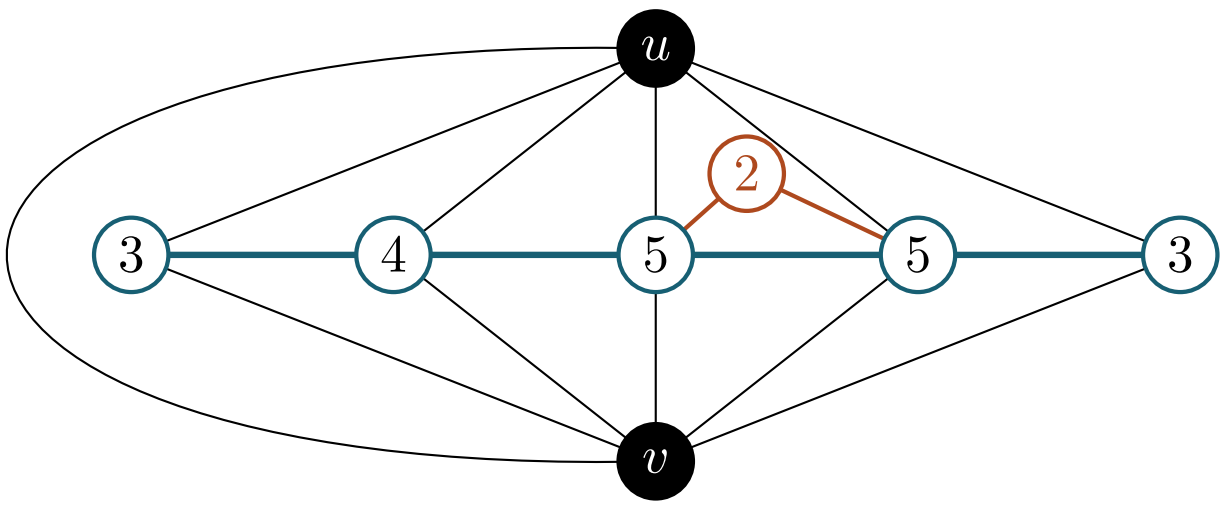

A \emph{strip} of length $k\ge2$ beside $uv$ consists of $k$ internally
disjoint two-edge paths from $u$ to $v$, with their middle vertices
joined in order. The first and last middle vertices are cubic and
all others have degree four. Any two consecutive fours can both be
raised to five at the cost of one two by drawing a two-edge path
beside their common edge (Figure~\ref{fig:mixed}). We may do this
for disjoint pairs within a strip, and several strips can use the
same edge $uv$ since it stays in place.

\roomfor{15\baselineskip}
\begin{samepage}
Before placing any strips, we use the face pairs of Lemma~\ref{lem:sharp-allocation}.
For $N\ge5$, replace $ij$ in $uij,vij$ by a path and join its
internal vertices to $u,v$. Each four placed this way supplies a unit
on $uv$. The pairs share no face and $ij$ carries no units.
Place as many fours as possible and let $w$ count those left.
If $w>0$, no edge still needing units has an assigned face pair.
For $2\le N\le4$ take $w=b$.

There are now $V$ units to supply on at most $m$ edges, where
\[
 V=3x+w+y-d-\eta,\qquad
 m=\begin{cases}
 N-\mathbf1_{d>0},&2\le N\le4,\\
 N+1,&N\ge5,\ w=d=0,\\
 N-1,&N\ge5,\ w=0,\ d>0,\\
 6,&N\ge5,\ w>0,\ d=0,\\
 3,&N\ge5,\ w>0,\ d>0 .
 \end{cases}
\]
\end{samepage}
The remaining degree $2d$ at the apex $v$ costs $f$ pairs of fives
and $t$ twos. Subdivide one edge in each of $s$ disjoint icosahedra,
identify the new vertices with $v$ and attach $d-s$ triangles there.
This gives
\[
 (f,t)=(6s,2(d-s)),\qquad 0\le s\le\min\{d,\lfloor y/6\rfloor\}.
\]
For $d\ge3$ and $y\ge d-1$ there is also a choice with $t=4$.
Cone the square of a path on $2d-2$ vertices from $v$. Draw a
two-edge path beside each of four edges, namely the first and last
edges of the original path and the two spokes to its endpoints.
This gives $(f,t)=(d-1,4)$. Write $J=y-f$ for the pairs of fives left.

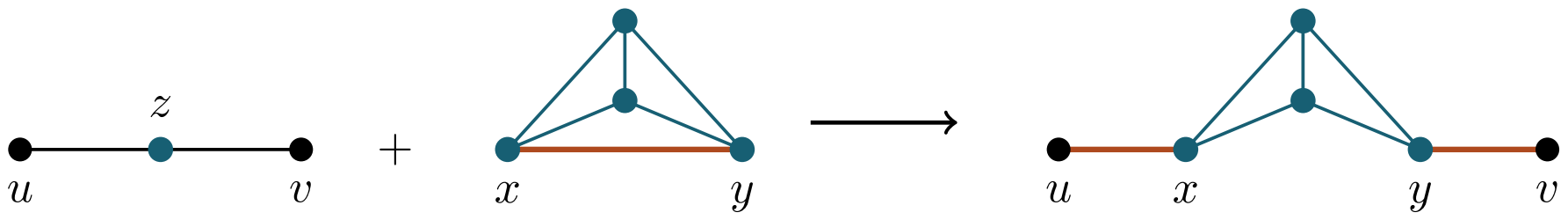
\begin{figure}[htbp]\centering
\begin{tikzpicture}[scale=.92, every node/.style={font=\small},line width=.7pt,
  old/.style={circle,inner sep=1.8pt,fill=black},
  new/.style={circle,inner sep=1.9pt,fill=accent}]
\draw (-1.15,0)--(0,0)--(1.15,0);
\node[old,label=below:$u$] at (-1.15,0){};
\node[old,label=below:$v$] at (1.15,0){};
\node[new,label=above:$z$] at (0,0){};
\node at (1.92,0) {$+$};
\begin{scope}[xshift=3.8cm]
\draw[accent] (-.96,0)--(0,1.05)--(.96,0) (0,1.05)--(0,.4)--(-.96,0) (0,.4)--(.96,0);
\draw[warm,very thick] (-.96,0)--(.96,0);
\node[new,label=below:$x$] at (-.96,0){};
\node[new,label=below:$y$] at (.96,0){};
\node[new] at (0,1.05){};\node[new] at (0,.4){};
\end{scope}
\draw[->,line width=.9pt] (5.32,.22)--(6.52,.22);
\begin{scope}[xshift=9.35cm]
\draw[accent] (-.96,0)--(0,1.05)--(.96,0) (0,1.05)--(0,.4)--(-.96,0) (0,.4)--(.96,0);
\draw[warm,very thick] (-2,0)--(-.96,0) (.96,0)--(2,0);
\node[old,label=below:$u$] at (-2,0){};
\node[old,label=below:$v$] at (2,0){};
\node[new,label=below:$x$] at (-.96,0){};
\node[new,label=below:$y$] at (.96,0){};
\node[new] at (0,1.05){};\node[new] at (0,.4){};
\end{scope}
\end{tikzpicture}

\caption{Replacing a two by a plane graph. The highlighted edge
$xy$ is opened up to give the two attachments to $u,v$.}
\label{fig:splice}
\end{figure}

\paragraph{Saving a two.}
Suppose a two $z$ has neighbours $u,v$ and another plane graph has
an outer edge $xy$. We can delete $z$ and $xy$ and add $ux,yv$.
The second graph fits in a thin neighbourhood of the path $uzv$,
with all surviving degrees unchanged. For example, a tetrahedron
supplies four threes in this way (Figure~\ref{fig:splice}).
We will use an icosahedron instead, obtaining twelve fives for
each two removed.

If $J'$ pairs of fives remain after using the strips, write
$J'=6k+i$ with $0\le i<6$. Replacing $k$ twos saves $k$ units of cost.
If $i>0$, Lemma~\ref{sp:lem:pair} with $g=5$ and $i-1$ repetitions
adds all $i$ pairs for one two. An adjacent cubic pair, when available,
allows us to add them for free by the tetrahedron step of the same lemma.

Write $[E]$ for the indicator of $E$. For a budget
$G\ge5$ we can therefore finish whenever
\begin{equation}\label{eq:finish}
 t+L+[i>0]+[\text{some fours remain}]\le G+k,
\end{equation}
where $L$ counts twos used on the edges. Indeed, let $F$ be the sum
of the two indicators. Subdivide edges until there are $G+k-F$ twos, then make
the $k$ replacements. At least $G-F\ge3$ twos remain. After adding
the fives, if the number of remaining fours is odd, attach a triangle
at a two to obtain one four at a net cost of one two. The remaining
pairs cost nothing by Lemma~\ref{sp:lem:pair} with $g=4$.

\roomfor{9\baselineskip}
\begin{lemma}\label{lem:mixed}
Suppose $x\ge m$ and $2x+w+m\le V+1$. Put
\[
 \ell=\min\left\{J,\left\lfloor\frac{V-2x-w-m+1}{2}\right\rfloor\right\}.
\]
The strips can accommodate all $x$ cubic pairs, all $w$ fours and
$\ell$ pairs of fives, at a cost of $L=V-2x-w-\ell$ twos.
Thus \eqref{eq:finish} applies with $J'=J-\ell$ and no fours left.
\end{lemma}
\begin{proof}
Pad the edge capacities $k_i$ with zeros to length $m$. We have
\[
 \sum_i\lfloor k_i/2\rfloor\ge\lceil(V-m)/2\rceil\ge x+\ell .
\]
At least one edge has capacity at least two. The combined capacity of
such edges is at least $V-m+1\ge2x+w+2\ell$. Since there are at most
$m\le x$ of them, give each a cubic pair. The first inequality lets
us put the remaining cubic pairs and the $\ell$ pairs of fives on
these edges, and the second leaves room for all $w$ fours. On each
edge form one strip per cubic pair, putting the fours and the paired
fives inside the first strip (Figure~\ref{fig:mixed}). Each unused
unit costs one two, as does each pair of fives. This gives the stated $L$.
\end{proof}

For example, when $d=\eta=0$ and $x\ge m$ we can take
$\ell=\min\{y,\lfloor(x+y-m+1)/2\rfloor\}$. Writing $y-\ell=6k+i$ gives
\[
 T(h)\le x+y-\ell-k+[i>0].
\]
Indeed the strips leave $x+5k+i$ twos after the replacements, enough
for the last insertion if $i>0$. In particular $\ell=y$ gives $T(h)\le x$.

\begin{lemma}\label{lem:rates}
Suppose $V\ge2x$. Write $J=6k+i$ with $0\le i<6$ and put
\[
 P=\max\{0,\lceil(V-m)/2\rceil\},\qquad e=\max\{0,m-x\}.
\]
For $G\ge5$ either condition below gives $T(h)\le G$, with the
second available when $x\le P$.
\begin{align}
 t+V-x-\min\{x,P\}+[w>0]+[i>0]
     &\le G+k, \tag{I}\label{eq:chains}\\
 t+\max\{2e,V+e-2x-w,m-1\}+[i>0]+[V<w+2x+m]
     &\le G+k. \tag{II}\label{eq:fours}
\end{align}
\end{lemma}
\begin{proof}
There are at least $P$ disjoint pairs of units on common edges.
For \eqref{eq:chains}, place each cubic pair on two units while
possible. If we run out of double places, every positive capacity
is one. Each remaining pair supplies one unit by deleting the base
edge (Figure~\ref{fig:units}). There are enough units since $V\ge2x$.
All insertions on one edge use separate sectors, with any deletion
made last. Filling the unused units with twos gives
$L\le V-x-\min\{x,P\}$ in \eqref{eq:finish}.

For \eqref{eq:fours} we spread the $x$ cubic pairs over as many
edges of capacity at least two as possible. On a covered edge
every further unit can take a four inside a strip. On an uncovered
edge $uv$ of capacity $l\ge2$ we may join both ends to all vertices
of a path of $1\le s\le l-1$ fours. One two-edge path from $u$ to
the first vertex and another from $v$ to the last complete their
degrees. This supplies $s+1$ units at a cost of two twos, even for
$s=1$.

We place as many fours as possible. If all $w$ are placed, at most
$e$ strips on uncovered edges each save one less two than the number
of fours they contain. The cost is at most $V-2x-w+e$.
If some fours remain, all covered edges are full. When $x$ distinct
edges were covered, each remaining edge costs at most two twos,
giving $2e$. Otherwise at least one edge was covered and each
uncovered edge has capacity at most one, giving $m-1$. With fours
left, at least $V-2x-m$ have been placed, since each uncovered
edge loses at most one place. Thus a four can remain only when
$V<w+2x+m$.

Substituting these bounds in \eqref{eq:finish} gives \eqref{eq:fours}.
\end{proof}

%% file: stability.tex
\roomfor{14\baselineskip}
\begin{samepage}
\subsection{Stability near the maximum}\label{sec:stable}
If one two per cubic pair suffices, a list close to the maximum
must consist almost entirely of threes. We show that when this
budget is insufficient, the list itself must be short.

\begin{theorem}\label{thm:stability}
Let $h$ be a graphic list of length $p\ge4$, minimum degree at least
three and sum $6p-12$. Let $a$ count its threes, $x=\lfloor a/2\rfloor$
and $\sigma=p-2x$. For any nonnegative integer $\delta$,
\[
 p\le 2T(h)+5+2\delta
 \quad\Longrightarrow\quad
 T(h)\le x\quad\text{or}\quad p\le69+12\delta .
\]
Under the same hypothesis, $p-a\le\sigma\le69+12\delta$, improving to
$\sigma\le5+2\delta$ for $p>69+12\delta$. In particular these bounds
hold for $\delta=M(p)-T(h)$. If $T(h)\ge p/2-o(p)$, all but $o(p)$
entries are three.
\end{theorem}
\end{samepage}
\begin{proof}
Write $T=T(h)$ and assume $p\le2T+5+2\delta$ and $T>x$.
We may take $p\ge16$ and $T>18$, since otherwise $p\le41+2\delta$.
Then $6p-12>5p$ gives $N\ge1$ and Lemma~\ref{lem:one-all} excludes
$N=1$. Recall
\[
 p=N+2x+b+2y,\quad V=3x+w+y-d-\eta,\quad
 0\le d\le\max\{0,y+\eta-x\}.
\]
Thus $V\ge2x$ (for $x>0$ use $d\le y$ and $\eta\le x$).
We have $1\le m\le N+1$, with $m\le6$ if $w>0$ and $m\le N-1$
if $d>0$.

The comparison between $x$ and $m$ determines how we use the strips.
If $x\ge m$, we can put a cubic pair on every edge of capacity at
least two and use the remaining space for fours and fives. If $x<m$,
we must allow for uncovered edges. In each case we obtain an upper
bound on $T$ by observing that the corresponding sufficient condition
must fail at the integer budget $G=T-1$.

\paragraph{Enough cubic pairs to cover every loaded edge ($x\ge m$).}
Take $(f,t)=(0,2d)$ for $d\le2$ and $(d-1,4)$ otherwise.
Now $A=V-2x-w=x+y-d-\eta\ge m-1$. Lemma~\ref{lem:mixed}
and \eqref{eq:finish}, with $J-\ell=6k+i$, give
\[
 T+k\le t+A-\ell+[i>0].
\]
If $\ell=J$, then $d=0$ would give $T\le x$. For $d>0$ we have
$y-x\ge d-\eta$ and $2(y-f)\le A-m+1$, forcing
$2d\le2f-m+1$, impossible since $f<d$. Thus $\ell<J$ and the floor in
Lemma~\ref{lem:mixed} gives $2\ell\ge A-m$.

Since $[i>0]-k\le1$, we have $T\le t+x+y-d-\eta-\ell+1$.
Substitute this in $N+2x+b+2y\le2T+5+2\delta$ and cancel $2x+2y$.
Then use $2\ell\ge x+y-d-\eta-m$ to obtain, in turn,
\[
 \begin{aligned}
 N+b+2\ell &\le 7+2\delta+2(t-d-\eta),\\
 x+y+b &\le 7+2\delta+2t-d+(m-N-\eta)
         \le 8+2\delta+2t-d .
 \end{aligned}
\]
Here $m\le N+1$. Since $t-d\le2$ and $2t-d\le6$, we conclude that
\[
 p\le (N+b)+2(x+y+b)\le(11+2\delta)+2(14+2\delta)=39+6\delta .
\]
For $d=0$ we also have $t=0$, so the same sum gives
$p\le(7+2\delta)+2(8+2\delta)=23+6\delta$.
The argument in this case needs only $T\ge6$ for the budget test.
Smaller $T$ gives $p\le15+2\delta$ directly. Thus at $\delta=0$,
$d=0$ and $x\ge m$, every candidate of order at least $24$ has
$T\le x$ and hence $\sigma\le5$.

\paragraph{When some edges may have no cubic pair ($x<m$).}
If $y\ge6d$ take $s=d$, so $(f,t)=(6d,0)$. Otherwise keep the
preceding choice. It is available even for $x=0$ since $d\le y+1$.
In both cases $t\le4$, $t-d\le2$, $2t-d\le6$ and
\[
 C:=12(t-d)+2f\le24,\qquad C\le0\ \text{or}\ y\le23 .
\]
Indeed, the first choice gives $C=0$. For the other choice either
$d\le4$ and $y<6d$, or $d\ge5$ and $C=46-10d<0$.

Let $k=\lfloor(y-f)/6\rfloor$ and $e=m-x$. Recall that
at least $P=\max\{0,\lceil(V-m)/2\rceil\}$ disjoint pairs of units
lie on common edges. Allowing one two for the last pairs of fives
in Lemma~\ref{lem:rates} gives
\begin{align}
 T+k &\le t+1+[w>0]+V-x-\min\{x,P\}, \label{eq:stable-first}\\
 T+k &\le t+1+[V<w+2x+m]+\max\{2e,V+e-2x-w,m-1\}
           \quad (x\le P). \label{eq:stable-second}
\end{align}
If $x>P$, then $V\le2P+m$ and \eqref{eq:stable-first} gives
$T\le t+2+m$. Hence $w=0$, since otherwise $T\le12$.
Using $2P\ge V-m$ in the same inequality yields
\[
 2T\le2t+2+V-2x+m\le 8+x+y+m .
\]
Thus $x+y+b\le14+2\delta$ by $m\le N+1$.
Also $T\le t+1+V-x\le3+2x+y$, giving $p\le67+10\delta$.

It remains to consider $x\le P$. In \eqref{eq:stable-first} both
$x$ and $y$ cancel on comparison with $p\le2T+5+2\delta$, leaving
\begin{equation}\label{eq:stable-gap}
 N+b+2k+2d\le7+2\delta+2t+2w+2[w>0].
\end{equation}
Since $2y\le12k+2f+10$, when $w=0$ six times \eqref{eq:stable-gap} gives
\[
 p\le52+12\delta+C+2x-5N .
\]
For $d=0$ we have $C=0$ and $x\le N$. For $d>0$ we have
$x\le N-2$ and $N\ge2$, so in either case $p\le66+12\delta$.

Suppose $w>0$. Then $m\le6$, so only the middle term in the maximum
in \eqref{eq:stable-second} can give $T>18$. If $V<w+2x+m$, then
$x+y-d\le m$ since $\eta\le1$, giving $T\le t+2+m+e\le18$.
Thus the indicator vanishes. Substitution in \eqref{eq:stable-second}
now gives
\begin{equation}\label{eq:stable-order}
 N+b+2x+2k+2d\le7+2\delta+2t+2m .
\end{equation}
For $y\le23$ this alone gives $p\le7+2\delta+4+12+46=69+2\delta$.
Otherwise $C\le0$. Adding \eqref{eq:stable-gap} and
\eqref{eq:stable-order} and using $w\le b$ gives
\[
 2(k+d-t-\delta)\le8+m-N-x\le9 .
\]
The integer in parentheses is at most four. To recover $p$ from
\eqref{eq:stable-order}, add $2y-2k-2d$ to both sides and use
$2y\le12k+2f+10$. Grouping the terms with $C=12(t-d)+2f$ gives
\[
 \begin{aligned}
 p&\le17+2m+2\delta+10k+2(t-d)+2f\\
  &=17+2m+12\delta+10(k+d-t-\delta)+C\\
  &\le17+12+12\delta+40=69+12\delta .
 \end{aligned}
\]

Finally, $T\le x$ gives $\sigma=p-2x\le5+2\delta$ directly.
The cut bound $M(p)\ge B(p)$ implies $p\le2M(p)+5$, so the actual
deficit satisfies the hypothesis. Taking
$\delta=\max\{0,\lceil p/2-T\rceil\}$ gives the asymptotic assertion.
\end{proof}

\begin{corollary}\label{cor:direct}
For $p\ge70$ the maximum and all its equality cases in
Theorem~\ref{thm:budget} follow without finite enumeration.
\end{corollary}
\begin{proof}
If $T(h)\ge B(p)$ then $p\le2T(h)+5$. Theorem~\ref{thm:stability}
gives $\sigma\le5$, and Lemma~\ref{lem:narrow-all} leaves only
the lists already shown to attain $B(p)$ in Section~\ref{sec:spectrum}.
\end{proof}

%% file: exact-finite.tex
\section{Completing the classification}\label{sec:finite}

For $8\le p\le69$ we still have to exclude ties outside the
stated families. We seek a realization at cost $G(p)=B(p)-1$
for each such list. A realization at cost $B(p)$ would leave open
the possibility of a tie.

\subsection{Reducing the search to degree counts}
For $16\le p\le69$, Lemmas~\ref{lem:narrow-all} and~\ref{lem:one-all}
settle $\sigma\le5$ and $N=1$. When $N=2$ the two targets have
sum $6x+2b+2y\le2(p-1)$, so $x\le y+1$. We therefore test the
following nonnegative integer parameters.
\[
\begin{gathered}
 N\ge2,\qquad N+b+2y\ge6,\qquad 16\le N+2x+b+2y\le69,\\
 x\le y+1\ \text{if }N=2,\qquad 0\le d\le\max(0,y+\eta-x),\\
 w\le b,\qquad w=b\ \text{if }N\le4,\qquad d+\eta\le3x+w+y .
\end{gathered}
\]
We try every allowed apex choice $(f,t)$. Two further operations
reduce the number of individual lists to check.

\emph{Gluing along an edge.} An icosahedron attached along an edge,
keeping that edge, supplies four units and uses ten fives. For
$q\in\{0,1,2\}$ copies require $4q\le V$, $5q\le J$ and, when $q>0$,
$V-4q+4>3m$. Before each attachment some edge then carries at least
four units. Update $(V,J)$ to $(V-4q,J-5q)$, using separate sectors
if the same edge is chosen twice.

\emph{Pairing fours.} For $V\ge2x$ recompute $P$ and $J=6k+i$ as in
Lemma~\ref{lem:rates}. In \eqref{eq:chains} first use $x+r$ cubic
pairs, where $r=\min\{\lfloor w/2\rfloor,\lfloor V/2\rfloor-x\}$.
If a pair is present, grow $i$ tetrahedra on it before raising
$r$ pairs to fours by one two-edge path each. The extra cost $r$
cancels the $r$ additional units guaranteed by these pairs. This gives
\[
 t+V-x-\min\{x+r,P\}+[2r<w]+[x+r=0][i>0]\le G(p)+k
\]
as a sufficient condition.

For each choice with $V\ge2x$ we try this inequality,
\eqref{eq:fours} and Lemma~\ref{lem:mixed} whenever applicable.
We keep $(N,x,b,y)$ if some allowed $w,d$ defeats all choices.
At fixed $N,x,y,w,d$ a success persists as $b$ increases, since
only the budget changes and it is nondecreasing.

There are $2\,823$ retained groups, all of order at most $41$.
Within a group the two parities $\alpha,\gamma\in\{0,1\}$ give the
counts $2x+\alpha,b,2y+\gamma$ of threes, fours and fives.
The remaining $N-\alpha-\gamma$ entries are enumerated in
nonincreasing order between $6$ and $p-1$ with the required sum.
For $8\le p\le15$ we enumerate the entries directly between $3$
and $p-1$. We omit only the four stated maximizers at orders
eight and nine, and the cases $\sigma\le5$ from order ten on.
The degree cap is sufficient for graphicality by Section~\ref{sec:maximal}.

\subsection{Checking the remaining lists}
A certificate specifies a plane triangulation with nonnegative
integer edge weights. We delete the zero-weight edges. An edge
of weight $l\ge1$ stays in the drawing, with $l-1$ two-edge paths
beside it through fresh vertices. Thus the original vertices have
their weighted degrees, at cost $\sum_e\max\{0,l_e-1\}$.
This is the loop-free case of Lemma~\ref{lem:compact-support}.

Most certificates start with a triangle. Each new vertex joins
the corners of a marked face and one of the three new faces is
marked for the next step. The face choices concern the triangulation
before deleting edges. For example, start with the triangle $012$
and insert vertices $3,\ldots,8$ in the successive faces
\[
 012,\quad123,\quad134,\quad145,\quad456,\quad457.
\]
Giving edges $23,34$ weight zero, edge $67$ weight three and all
others weight one yields $(6^5,3^4)$ at cost two. This is the upper
bound in Proposition~\ref{prop:nine-tie} used by the formal proof.
The obstruction argument there explains why this particular list
cannot be included in the strict check.

For the other $27$ certificates the triangulation is specified by
oriented triangular faces. The independent checker verifies the links at each
vertex, opposite orientations along each edge, connectedness and
Euler characteristic two. These conditions give a triangulated
sphere. The same degree and cost checks apply. Lean checks
these $27$ realizations separately via their cyclic orders at the
vertices, using kernel reduction.

\begin{center}
\begin{tabular}{@{}lrrr@{}}
\toprule
Cases requiring a strict bound & Lists & Face insertions & Other spheres\\
\midrule
Orders $8$--$15$ & $11\,055$ & $11\,028$ & $27$\\
Retained groups, $16\le p\le41$ & $2\,934\,493$ & $2\,934\,493$ & $0$\\
\midrule
Total & $2\,945\,548$ & $2\,945\,521$ & $27$\\
\bottomrule
\end{tabular}
\end{center}
Every listed realization has cost at most $G(p)$. Thus for $p\ge8$ the only
lists with $T(h)\ge B(p)$ are those of Section~\ref{sec:maximal},
all with value $B(p)$. This proves Theorem~\ref{thm:budget}.

\paragraph{Reproducibility.}
In the supplement, \texttt{equality/run.py} generates the certificates
and checks the counts independently of Lean. Lean proves the coverage
of the enumeration, the validity of the three tests and the
passage from a certificate to a simple planar realization.
The proofs of \texttt{maximum\_all} and \texttt{classification\_all} in
\texttt{AllOrders.lean} use three \texttt{native\_decide} checks, for the
parameter scan and the two rows of the table. These rely on Lean's
native compiler. The proofs for orders four through seven in
\texttt{LowOrders.lean}, the stability theorem and the direct proof
from order $70$ in \texttt{Direct.lean} use only the standard
logical axioms of Lean.

%% file: one-pass.tex
For a graphic list $d$ at the sparse boundaries, recognition asks whether $T(d)=0$.
The exceptions in Theorems~\ref{sp:thm:first} and~\ref{sp:thm:next}
are recognizable from a few multiplicities and the two largest entries.
The inequality~\eqref{eq:eg-margin} explains why these same statistics,
together with the sum, suffice even if the input is not known to be graphic.

For $n>d_1\ge\cdots\ge d_n>0$ of even sum, the Erd\H{o}s--Gallai inequalities
need only be checked at the ends of blocks of equal entries~\cite{tv}.
One can also stop at the last index $k$ with $d_k\ge k$, checking that
index and all earlier block ends~\cite{miller}. In our sparse range a
planar edge test leaves only the first two inequalities to check. The
two largest entries can be found in a single pass in any input order.

\begin{samepage}
\begin{theorem}\label{thm:stream}
For a list of $n$ positive integers with $S\le4n-2\ell$, one can decide
in a single pass whether the list is planaric, using $O(n)$ operations
on a word RAM and $O(\log n)$ bits of working space. The list may be
unsorted and need not be graphic. Every deterministic exact one-pass
algorithm requires $\Omega(\log n)$ bits in the worst case, even for
nonincreasing graphic lists without ones. The stream gives $n$ and
the individual entries, with no separate sum.
\end{theorem}
\end{samepage}

\begin{proof}
An odd sum rules out a graph. When $p\ge3$, a second reason for
rejection is $p+j<6$, since~\eqref{eq:core-cut} forces $2p-j\le3p-6$ in any planar realization.

By~\eqref{eq:eg-margin}, when $p\ge3$ the planar edge test makes all
Erd\H{o}s--Gallai inequalities with $k\ge3$ automatic. For
$p\le2$ we have $d_k\le2$ for $k\ge3$, whence
$\Delta_k-\Delta_{k-1}\ge2(k-1)-2d_k\ge0$.

It remains to test $d_1\le n-1$ and, when $n\ge2$,
\[
 d_1+d_2\le2+2n-\ell-\min\{2,d_1\}-\min\{2,d_2\}.
\]
For the second inequality we used $\sum_i\min\{2,d_i\}=2n-\ell$.
The algorithm keeps the running length, the running sum, the counts of ones,
twos and threes, and the two largest entries $d_1\ge d_2$ (allowing ties).
These seven numbers give $p,t,\ell,j$ and settle the first two
cases of Theorem~\ref{sp:thm:next}.

Every other exception on either boundary has the form
$(A,B^r,L)$ with $A\ge B\ge4$, $r\ge1$ and all entries of $L$
in $\{1,2,3\}$. If the seven numbers match, removing $L$ and one
maximum $A$ leaves $r$ entries of sum $rB$. Each is at most the
second-largest entry $B$, so all equal $B$. Thus no other
multiplicities are needed. Each statistic fits in $O(\log n)$ bits.
Kir\'aly's linear-time test for graphicality works with a sorted
list~\cite{sp:kiraly}. Here each update takes constant time in the input order.

\begin{samepage}
For the lower bound, set $t=n-5$ and consider the following lists for
$\lceil t/4\rceil\le i\le k\le\lfloor t/2\rfloor$.
\[
 d_{ik}=(t+4,\ 4+2i,\ 4+t-2k,\ 4,\ 4,\ 2^t).
\]
\end{samepage}
These lists are nonincreasing, since $i\le k\le t/2$ and $i+k\ge t/2$. To see
that they are graphic, start with $K_5$ and join all $t$ new vertices to the
first vertex, $2i$ of them to the second and a disjoint $t-2k$ of them to the
third. Pair up the remaining $2(k-i)$ new vertices. The sum is
$4n-2(k-i)$. When $i=k$, the five core vertices force $K_5$. When $i<k$ and
$n>6$, Theorem~\ref{sp:thm:first} gives a planar realization.

If two prefixes $(t+4,4+2i)$ and $(t+4,4+2k)$ with
$i<k$ left the same state, the common suffix $(4+t-2k,4,4,2^t)$ would give the
same answer for $d_{ik}$ and $d_{kk}$. The $\Omega(n)$ possible prefixes
therefore require distinct states, and hence $\Omega(\log n)$ bits.
\end{proof}

%% file: boundary-proofs.tex
\section{The two leaf-free classification results}\label{sp:app:proofs}

\subsection{Statements and the smallest cores}\label{sp:sec:small}
Here we prove the two results used in Section~\ref{sp:sec:leaves}.
The obstructions are confined to small cores, but the same reductions
work for several core sizes. We therefore prove both results together,
in decreasing order of the minimum core degree.

Write $h_1\ge\cdots\ge h_p\ge3$ for the core degrees and $H$ for their sum.
With no leaves, $S=4n-2j$, where $j=1$ on the lower boundary and $j=0$
on the upper one. The number of twos and the degree bound $n-1$ are
\begin{equation}\label{sp:eq:budget}
 t=H/2-2p+j,\qquad U_{\max}=p+t-1.
\end{equation}
For $p\ge1$ we use~\eqref{eq:compact-support} in the following form.
It suffices to find a plane multigraph $M$ of degrees $h$ with
$s(M)-\lambda(M)\ge2p-j$.

\begin{proposition}\label{sp:prop:small}
For a leaf-free graphic sequence on either boundary with $p\le7$,
the nonplanaric sequences are as follows. For $j=1$ the only one is
$(4^5,2)$. For $j=0$, every sequence with $p=5$ is nonplanaric.
With $p=6$ the exceptions are the lists with exactly three core entries equal to three,
together with $(5,4^4,3)$, $(5^5,3,2^2)$ and $(6,4^5,2)$.
With $p=7$ they are $(4^7)$, $(6,5^2,3^4)$ and $(6^3,3^4,2)$.
\end{proposition}

\begin{proposition}\label{sp:prop:large}
If $p\ge8$, every leaf-free graphic sequence on either boundary is
planaric.
\end{proposition}

\begin{lemma}\label{sp:lem:eg}
Suppose $p\ge5$, $H$ is even, $j$ is a nonnegative integer, $p+j\ge6$,
and $t=H/2-2p+j\ge0$. Then $(h,2^t)$ is graphic exactly when $h_1\le U_{\max}$.
In that case $H-h_1-h_2\ge2p+2-2j$.
\end{lemma}
\begin{proof}
The first Erd\H{o}s--Gallai inequality is $h_1\le U_{\max}$. Since there are no
leaves, the right side of the second is $2+2(n-2)=2U_{\max}$, so the first
implies the second, $h_1+h_2\le2U_{\max}$, and gives
$H-h_1-h_2\ge H-2U_{\max}=2p+2-2j$. For $k\ge3$ the margin
in~\eqref{eq:eg-margin} is nonnegative since $p+j\ge6$.
\end{proof}

\paragraph{At most five core vertices.}
For $p\le4$, or for $p=5$ with a three, there are too few vertices
of the requisite degrees to serve as branch vertices in a subdivision
of $K_5$ or $K_{3,3}$. Hence every realization is planar by
Kuratowski's theorem. On the upper boundary \eqref{eq:core-cut} rules
out $1\le p\le4$ and forces the core to span $K_5$ at $p=5$.

On the lower boundary with $p=5$ and $h_5\ge4$, we use $K_5$ minus
the edge between the two smallest targets. This triangular bipyramid
is complete multipartite with these two vertices in one part and
three singleton parts. The residual degrees sum to $H-18=2t$.
Each singleton needs at most $h_1-4\le t$ extra copies by the degree
bound. The last part needs $h_4+h_5-6\le t$ unless all entries are four.
Indeed,
\[
 H-2(h_4+h_5)=(h_1-h_4)+(h_2-h_5)+h_3\ge4
\]
is even, with equality only when all five targets are four.
Lemma~\ref{sp:lem:multipartite} gives the required copies except
in that case. Then $t=1$, and every realization of $(4^5,2)$ is
a subdivision of $K_5$, as shown in the introduction.

\subsection{Cones, double fans and the octahedron}\label{sp:sec:tools}
A cone meets the maximum degree bound with equality when its apex
has enough incidences to supply all the other vertices. The following
version will also be useful on six vertices.

\begin{lemma}\label{sp:lem:cone}
Suppose $p\ge6$, $H$ is even and either $h_p\ge5$ or
$p=6$, $h_2\ge5$ and $h_6\ge4$. If $h_1\ge H/2-2p+5$, then
$T(h)=h_1-p+1$.
\end{lemma}
\begin{proof}
The square of a path on $q=p-1$ vertices is outerplanar with $2q-3$
edges and maximum degree four. For $q=5$ its degrees are $4,3,3,2,2$,
so assigning its largest degree to $h_2$ also covers the second case.
In the cone, each rim vertex can now reach its target by repeating its
spoke. This gives degree $H-h_1-4q+6$ at the apex. The remaining
incidences there form $h_1-H/2+2p-5$ loops. The support has $3p-6$
edges, so Lemma~\ref{lem:compact-support} gives cost $h_1-p+1$,
which is necessary by the degree bound.
\end{proof}

For a double fan the spokes pair incidences across two parts.
The edges within the parts let us balance their totals first.

\begin{lemma}\label{sp:lem:doublefan}
In the double fan $K_2\vee P_q$, let the two poles have residual degrees
$A\ge B$ and the path vertices total residual degree $R$, where all residual
degrees are nonnegative with even total and $R\ge A-B$. If $R<A+B$, or if
$R\ge A+B$ and $(R-A-B)/2$ extra copies of path edges fit within the residual
degrees of the path vertices, then extra copies of edges of $K_2\vee P_q$ fill
all residual degrees.
\end{lemma}
\begin{proof}
Spokes consume one incidence on each side, so the two totals must
first be equalized. For $R<A+B$, the pole edge takes $(A+B-R)/2$
extra copies, at most $B$ since $R\ge A-B$. For $R\ge A+B$, the assumed
path-edge copies reduce the path total to $A+B$. All remaining incidences
can now be paired across the two sides since every spoke is present.
\end{proof}

\begin{lemma}\label{sp:lem:sixfour}
For $p=6$, $h_6\ge4$ and $H$ even, we have
$T(h)=\max\{H/2-12,h_1-5\}$, except that $T(6,4^5)=2$.
\end{lemma}
\begin{proof}
The two lower bounds follow from the maximum number of edges on a six-vertex
planar support and from the maximum degree of a simple graph. For the upper bound we use
the octahedron for small $h_1$, a cone over an outerplane base for large
$h_1$ and a double fan in between.

If $h_1+h_6\le H/2-4$, take $K_{2,2,2}$ with parts $(h_1,h_6),(h_2,h_5),(h_3,h_4)$. Each
vertex needs its degree minus four in extra copies. For the last two parts,
$H-2(h_2+h_5)\ge h_4+h_6\ge8$ and $H-2(h_3+h_4)\ge h_5+h_6\ge8$ by the ordering of the
entries. Thus every part needs at most $(H-24)/2$, the first one by
assumption, and Lemma~\ref{sp:lem:multipartite} gives a completion at cost
$H/2-12$.

If $h_2=4$, then $H=h_1+20$ forces $h_1$ even. The octahedron covers
$h_1=4$. For $h_1\ge8$, a pentagon with one chord and a leaf at each
of its three degree-two vertices, together with $(h_1-8)/2$ isolated
edges, is an outerplane graph on $h_1$ vertices. Its cone gives the
required degrees at cost $h_1-5$.

For $(6,4^5,2)$ the six-valent vertex is universal. Its deletion in a planar
drawing would leave all the other vertices on one face and give the
outerplanar sequence $(3^5,1)$. Deleting its leaf gives a five-vertex,
seven-edge outerplanar graph of maximum degree at most three. Such a graph
triangulates a pentagon, whose two diagonals share a vertex of degree four, a
contradiction. Conversely, attaching a triangle at one vertex of the
octahedron realizes $(6,4^5,2^2)$.

For $h_2\ge5$ and $h_1\ge H/2-7$, Lemma~\ref{sp:lem:cone} applies.
In the remaining case with $h_2\ge5$, we have $h_1+h_6\ge H/2-3$ and
$h_1\le H/2-8$. Put $h_1,h_2$ at the poles of $K_2\vee P_4$. Here $A=h_1-5$,
$B=h_2-5$, $R=h_3+h_4+h_5+h_6-14$, and $R-(A-B)=H-2h_1-14\ge2$. If $h_1+h_2\ge H/2-2$, then
$R\le A+B$ and Lemma~\ref{sp:lem:doublefan} applies. Otherwise $h_1+h_6\le h_1+h_2\le H/2-3$
forces $h_1+h_2=H/2-3=h_1+h_6$, whence $h_2=h_3=h_4=h_5=h_6\ge5$. Now $R=A+B+2$, and any path
edge takes the one extra copy.
\end{proof}

\subsection{Minimum core degree at least five}\label{sp:sec:large}
On the upper boundary we first use Lemma~\ref{sp:lem:cone}
whenever $h_1\ge t+5$, regardless of whether any degree repeats.
Below this threshold we would like to remove two equal entries $g$
and restore them by Lemma~\ref{sp:lem:pair}. This lowers the degree
bound by $g-2$, so a large entry left behind can prevent the reduction.
A double fan lets us use such entries as poles. It also handles the
case in which all core degrees are distinct.

\begin{lemma}\label{sp:lem:fan}
Let $h$ be a core with $p\ge8$ and $h_p\ge5$. Suppose $H$ is even and
$t=H/2-2p\ge0$. If $h_1\le t+5$ and $h_1\le U_{\max}=p+t-1$, then $(h,2^t)$
is planaric in either of the following cases.
\begin{enumerate}
\item $h_2\ge p-1$ and $h_1+h_2-h_3\ge2p-4$.
\item All core entries are distinct.
\end{enumerate}
\end{lemma}

\begin{proof}
We assign the two largest targets to the poles of $K_2\vee P_{p-2}$,
where they leave residual degrees $A=h_1-p+1$ and $B=h_2-p+1$.
In case (1) these are nonnegative by hypothesis. In case (2) strict descent
gives $h_3\ge p+2$. The path vertices have total residual degree
$R=H-h_1-h_2-4p+10$, and $R-(A-B)=2(t+5-h_1)\ge0$. By
Lemma~\ref{sp:lem:doublefan} it suffices to show that extra copies
of path edges can reduce the path total to at most $A+B$.

Put $q=p-2$ and let $w_1\le\cdots\le w_q=h_3-4$ be the prescribed path
degrees less four. We can arrange these values along the path in any order.
Each endpoint has one additional residual incidence, which we set aside
until the final count.

In both cases we pair consecutive values starting from the largest,
leaving $w_1$ alone if $q$ is odd. Within each pair the smaller value
is the number of extra copies of their common edge. The larger vertex
retains the difference. With $w_0=0$, a singleton fits the same count
through the difference $w_1-w_0$. Thus the remaining total is the sum of
$k=\lceil q/2\rceil$ alternate gaps of $0,w_1,\ldots,w_q$, at most $w_q$.
In case (1), even after restoring the two endpoint incidences, this is
enough since $w_q+2=h_3-2\le A+B$.

In case (2) all $q$ gaps are positive integers. The $q-k$ omitted gaps
therefore reduce the bound to $w_q-(q-k)$, and each of the $k$ groups
still has a vertex with a spare incidence. We place the groups along
the path so that these vertices are adjacent between groups one and two,
three and four, and so on. One extra copy on each such link uses
$2\lfloor k/2\rfloor\ge k-1$ more incidences. Including the two at the
ends, the remaining total is at most
\[
 w_q-(q-k)-(k-1)+2=h_3-p+1\le A\le A+B .
\]
In either case the support has $3p-6\ge2p$ edges, so its cost is at most $t$.
\end{proof}

\begin{lemma}\label{sp:lem:high-core}
Every leaf-free graphic sequence on $S=4n$ with $p\ge6$ and
$h_p\ge5$ has a planar realization.
\end{lemma}
\begin{proof}
Lemma~\ref{sp:lem:sixfour} settles $p=6$, since
$h_1\le U_{\max}=t+5$ gives $h_1-5\le t$. We may assume
$h_1\le t+4$ by Lemma~\ref{sp:lem:cone}.

\paragraph{Seven core vertices.}
Put $g=h_7$. For $h_1>g$ we split a vertex $w$ of a six-vertex
multigraph along a repeated edge. This will give the fourteen
adjacencies needed on seven vertices. We omit $g$ and lower
the target at $w$ from $h_1$ to $h_1-g+4$. The six targets have sum
$K=H-2g+4$ and lie between five and $K/2-7$. The changed degree satisfies the
upper bound since $h_1\le t+4=H/2-10$. For the largest unchanged
degree $h_2$ the required bound $H-2(h_2+g)\ge10$ follows from
\[
 H-2(h_2+g)=(h_1-h_2)+(h_3-g)+h_4+h_5+h_6\ge3g\ge15 .
\]
Lemma~\ref{sp:lem:sixfour} yields a realization with $K/2-12$ twos.
Suppressing the degree-two paths gives $s(M)-\lambda(M)\ge12$, so the support
is a triangulation and there are no loops.

If $h_1-g\ge2$, the prescribed degree of $w$ is at least six and $w$ has at most
five distinct neighbours. For $h_1-g=1$ it is five, and we can choose an
octahedral support. The other five prescribed degrees belong to $\{g,g+1\}$,
so
\[
 K-2(h_2+5)\ge 5+5g-2(g+6)=3g-7\ge8,
\]
and the first construction in Lemma~\ref{sp:lem:sixfour} applies with $w$
opposite a vertex of prescribed degree $h_2$. Now $w$ has only four distinct neighbours. In
either case some edge $wu$ is repeated.

With parallel copies grouped into narrow bundles, let $v$ follow $u$
in the cyclic order around $w$ in the support. The sector between
$wu$ and $wv$ accommodates a new vertex $x$. Replacing the two facing
copies by $xu,xv$ and $g-2$ copies of $xw$ gives $x$ degree $g$.
At $w$ we lose two incidences and gain $g-2$, restoring its degree to $h_1$
(Figure~\ref{fig:split}). Since a copy of $wu$ survives, only $wv$ can
disappear from the support. The three new adjacencies give at least
$12-1+3=14$ support edges, so the subdivision cost is at most $H/2-14=t$.

\input{split-fig}

For $h_1=g$, parity forces $g$ even, hence $g\ge6$. Take the pentagonal
bipyramid with poles $0,1$ and equator $23456$ in cyclic order. Add one copy
each of $06,16$ and two copies each of $23,45$. Every degree is now six.
Adding $(g-6)/2$ copies of the Hamilton cycle $02314560$ gives the required
degrees on a support of fifteen edges. Subdivide each extra copy once and one
edge once more to use exactly $t$ twos.

\paragraph{Eight or more core vertices.}
Suppose a counterexample exists and choose one with $p$ minimal.
Lemma~\ref{sp:lem:fan} rules
out distinct core degrees. Choose the smallest repeated value $g$. After
removing two copies the core has $p'=p-2\ge6$ vertices and degree sum
$H'=H-2g\ge5p'$. To stay on the upper boundary we take
$t'=H'/2-2p'=t-g+4\ge\lceil p'/2\rceil\ge3$. If the new maximum $h'_1$ were at
most $p'+t'-1=U_{\max}-g+2$, the reduced sequence would be graphic by
Lemma~\ref{sp:lem:eg} and planaric by minimality, and since $t'\ge2$,
Lemma~\ref{sp:lem:pair} would then restore the equal pair. Hence
$U_{\max}-g+2<h'_1\le h_1$. Since $U_{\max}=p+t-1$, integrality gives
$h_1+g\ge p+t+2$. Together with $h_1\le t+4$, this gives $g\ge p-2$.

We claim $h_1\ge2p-4$. This holds immediately if $g\ge2p-4$. Otherwise remove a
largest entry and one remaining copy of $g$. Their removal leaves $p-2$
entries of sum $\widehat H=H-h_1-g$. Substituting $2t=H-4p$ in
$2(h_1+g)\ge2(p+t+2)$ yields $h_1\ge\widehat H-g-2p+4$. Since $g\ge p-2\ge6$ is the
smallest repeated value, at most one five occurs, so $\widehat H\ge6(p-2)-1$.
Using $g\le2p-5$ gives
\[
 h_1\ge\widehat H-g-2p+4\ge2p-4.
\]
Now $h_1+h_2-h_3\ge h_1\ge2p-4$, so Lemma~\ref{sp:lem:fan}(1) applies whenever
$h_2\ge p-1$. Since $h_2\ge g\ge p-2$, only $h_2=g=p-2$ remains. Then
$h_1+g\ge p+t+2$ and $h_1\le t+4$ force $h_1=t+4$.

For this last case take $K_2\vee P_{p-2}$ and erase one edge from the second
pole to the path. The second pole now has degree $p-2=h_2$. The first pole needs
$A=h_1-p+1$ more incidences, and the path vertices need $R=H-h_1-h_2-(4p-11)$ in
total. As $h_1=t+4$ and $h_2=p-2$, we have $R-A=4$. Each path vertex needs at
least one incidence, since its prescribed degree is at least five and its present degree
at most four. Double two vertex-disjoint path edges and supply every remaining
path incidence on its spoke to the first pole. The support has $3p-7\ge2p$
edges, so the subdivision count yields a realization with $t$ degree-two
vertices.
\end{proof}

The lower boundary with $p\ge6$ and $h_p\ge5$ now follows.
If $h_1=U_{\max}$, then $h_1=p+t-1\ge t+4=H/2-2p+5$,
so Lemma~\ref{sp:lem:cone} gives $T(h)=h_1-p+1=t$.
Otherwise $h_1\le U_{\max}-1$ and $H\ge5p$ gives $t\ge1$.
Removing one two leaves a graphic upper-boundary list by
Lemma~\ref{sp:lem:eg}. Subdividing an edge in its planar realization
restores the two.

\subsection{Minimum core degree four}
\begin{lemma}\label{sp:lem:four-layer}
For $p\ge6$ and $h_p\ge4$, a leaf-free graphic list on either
boundary is planaric except for $(6,4^5,2)$ and $(4^7)$,
both on the upper boundary.
\end{lemma}
\begin{proof}
For $p=6$, Lemma~\ref{sp:lem:sixfour} applies since
$H/2-12=t-j$ and $h_1-5\le t$. In its exceptional case
$h=(6,4^5)$ we have $t=1+j$, so only the upper boundary fails.

We induct on $p$, taking $p\ge7$ and $h_p=4$ since the preceding
subsection deals with larger minima. If $h_1=U_{\max}$, we put
the other $q=p-1$ core vertices on a cycle with $2-j$ noncrossing
chords having disjoint endpoints. Such chords exist since $q\ge6$.
The maximum degree is three, so we may attach leaves to give each
cycle vertex its target minus one. This uses
\[
 H-h_1-3q-2(2-j)=t
\]
leaves. The cone over this outerplane graph gives the required list.

Otherwise removing a four preserves $t$ and leaves a graphic list
by Lemma~\ref{sp:lem:eg}. If this list has a planar realization, it has $n'=p-1+t$
vertices and $2n'-j$ edges. Here $2n'-j<3n'-6$ unless $n'=6$ and $j=0$. Hence Lemma~\ref{sp:lem:insert} restores the four
except in that case, where $p=7$, $t=0$ and all targets are four.

For $(4^7)$ there is a short face count (see also~\cite{sh}). A realization
would be connected since every component has at least five vertices. Its even
degrees give a decomposition of the edges into simple cycles. Thus it is
bridgeless, and we may colour each face by the parity of the number of these
cycles surrounding it. Crossing any edge changes the colour, so the face
lengths in each colour sum to the number of edges, $14$. Its nine faces have
total length $28$, and every face has length at least three because the graph
is simple and bridgeless. Exactly one face is a quadrilateral, and the colour
without that face gives $3\mid14$, a contradiction.

The only nonplanaric residuals allowed by induction are $(6,4^5,2)$
and $(4^7)$. For the first parent $(6,4^6,2)$, deleting a spoke of a
pentagonal bipyramid gives $(5,4^5,3)$. A two-edge path beside the
spoke from the other pole to the same equatorial vertex gives the
desired degrees. The second parent $(4^8)$ is realized by a square
antiprism.
\end{proof}

\roomfor{20\baselineskip}
\subsection{Minimum core degree three}\label{sp:sec:three}
\begin{proof}[Completion of the proofs of Propositions~\ref{sp:prop:small} and~\ref{sp:prop:large}]
By Lemma~\ref{sp:lem:four-layer} it remains to consider $p\ge6$
with $r\ge1$ threes. First we settle two cases on the upper boundary.
We then use the same deletion of a three on both boundaries.

\roomfor{16\baselineskip}
\begin{samepage}
\paragraph{Six core vertices on the upper boundary.}
The cut count~\eqref{eq:core-cut} rules out $r\ge4$ and forces a
$K_{3,3}$ when $r=3$. Suppose $r=1$ or $2$. Any planar support
must have twelve edges and no loops by~\eqref{eq:compact-support}.

There are only two triangulations on six vertices. If the minimum
degree is four, all degrees are four and the complement is a perfect
matching, giving the octahedron. Otherwise removing a three leaves
the triangular bipyramid. Its faces are equivalent, and inserting
a vertex in any one of them gives $K_2\vee P_4$.

A target of three forces degree three in the support, so only
the double fan is possible.
Its two poles require $h_2\ge5$. If $h_2=4$, then
$H=h_1+20-r$, and $H\ge24$ together with $h_1\le H/2-7$ gives
\[
 4+r\le h_1\le6-r .
\]
Thus the only list excluded by the pole degrees is $(5,4^4,3)$.
\end{samepage}
For $h_2\ge5$ we put $h_1,h_2$ at the poles. With $h_6=3$, the
path targets $h_6,h_4,h_3,h_5$ give residual degrees
\[
 0,\quad h_4-4,\quad h_3-4,\quad h_5-3 .
\]
This order works also when $h_5=3$. In the notation of
Lemma~\ref{sp:lem:doublefan} we have
$R-(A-B)=H-2h_1-14\ge0$. Of the three path edges, only the two
meeting the third vertex can receive extra copies. They accommodate up to
$\min\{h_3-4,h_4+h_5-7\}$ extra copies, and the number we need,
if positive, is
\[
 (R-A-B)/2=(h_3+h_4+h_5-h_1-h_2-1)/2 .
\]
It is at most $h_4+h_5-7$ because
$(h_1-h_3)+h_2+h_4+h_5$ is odd and at least $5+4+3=12$.
It is at most $h_3-4$ if $h_1+(h_2-h_4)+(h_3-h_5)\ge7$.
This too is odd and is at least five. Equality with five forces
$h=(5^5,3)$. Here both poles are saturated and the three must
be at a path endpoint, so up to reversal the only path residuals
are $(0,1,1,2)$. They require two extra copies but permit only one.
This excludes $(5^5,3,2^2)$.

\paragraph{Seven core vertices with at least four threes on the upper boundary.}
If $r\ge5$, the five smallest entries sum to $15$, below the $16$
required by Lemma~\ref{sp:lem:eg}. For $r=4$ we have
$h_1+h_2+h_3=16+2t$ and $h_1\le6+t$. Thus $h_2\le5$ forces
$t=0$ and $(h_1,h_2,h_3)=(6,5,5)$.

For $h_2\ge6$ we use $K_2\vee(P_3\sqcup P_2)$, with degrees
$(6,6,4,3^4)$. The first three vertices form a
triangle. Their residuals $h_1-6,h_2-6,h_3-4$ sum to $2t$, and
the first two are at most $t$. By Lemma~\ref{sp:lem:multipartite}
we can finish unless $h_3\ge5+t$. In that case
$h_1+h_2-h_3\le6$, and since $h_1\ge h_2\ge h_3$ and $h_2\ge6$,
all three targets equal six.

Both remaining lists force a subdivision of $K_{3,3}$. In either
$(6,5^2,3^4)$ or $(6^3,3^4,2)$ let $X$ be the three vertices of
largest degree and $Y$ the rest. Their degree sums differ by four,
so $e(X)-e(Y)=2$ and $e(Y)\le1$. A three isolated in the subgraph
on $Y$ sees all of $X$. Three such vertices already give $K_{3,3}$.

The only other possibility is that the unique edge $uv$ in $Y$
joins two threes. The other two threes see all of $X$, and $u,v$
each see two vertices of $X$. Together they see all three, since
every vertex of $X$ has degree at least $n-2$ and therefore misses
at most one other vertex. The two edges from $u$ to $X$ and the
path through $v$ to the third vertex of $X$ complete the subdivision.

\roomfor{15\baselineskip}
\paragraph{The common induction.}
We now induct on $p$, starting at $p=6$ on the lower boundary
and $p=7$ on the upper one. At $p=7$ on the upper boundary we
only need $1\le r\le3$. Since $H=4p+2t-2j>3p$, we have $h_1\ge4$,
so deleting a three and lowering a maximum preserves $t$.
On the upper boundary the presence of a three forces $h_1\ge5$.

\roomfor{11\baselineskip}
If two entries equal $U_{\max}$, the other $p-2$ entries sum to
\[
 H-2U_{\max}=2p+2-2j\ge3(p-2).
\]
Thus $p\le8-2j$. At $p=7$, $j=0$ the other five would sum to
at least $20-r\ge17>16$, a contradiction. In the remaining range $p\ge8-2j$, so
equality holds, $p=8-2j$, and all the other entries are threes.
The graph
\[
 K_2\vee\bigl((3-j)K_2\sqcup tK_1\bigr)
\]
is a subgraph of a double fan and realizes the list.

Otherwise deleting a three and lowering a maximum leaves $p-1$
core vertices, $t$ twos and maximum at most $U_{\max}-1$.
Since $p-1+j\ge6$, Lemma~\ref{sp:lem:eg} gives graphicality.
A planar residual lifts by Lemma~\ref{sp:lem:insert}, so only
exceptional residuals need attention.

On the lower boundary the sole exception is $(4^5,2)$. To recover
the original maximum one must raise a four, so the original list
was $(5,4^4,3,2)$. Instead we lower a four when deleting the three.
The new residual $(5,4^3,3,2)$ is graphic by
Lemma~\ref{sp:lem:eg} and planaric by the five-core case.
Lemma~\ref{sp:lem:insert} now applies at the lowered vertex.

On the upper boundary an exceptional residual requires $p=7$ or
$8$. At $p=7$ the residual has $r-1\le2$ threes since the
maximum we lowered was at least five. This excludes the entire
family with three threes. Raising a maximum or an entry one below
it gives the same eight choices counted in Section~\ref{sp:sec:leaves}.
Here we append a three in place of the leaf. The five nonuniversal
cases are the middle column of Table~\ref{sp:tab:leaf} before this insertion.
The alternative residuals on the right are planaric by the
classification at $p-1$, using the first two rows at $p=7$ and
the last three at $p=8$. Inserting the three therefore suffices.

The three parents with a universal maximum are
\[
 (6,4^4,3^2),\qquad (7,4^5,3,2),\qquad (7,5^2,3^5).
\]
The cone over a hexagon $012345$ with chords $02,35$ realizes
the first. Attaching a leaf at $1$ before coning gives the second.
For the third, a triangle with a further triangle attached at each
of two distinct vertices is outerplane with degrees $(4^2,2^5)$.
Its cone gives the required list. This completes the induction on
both boundaries.
\end{proof}

%% file: split-fig.tex
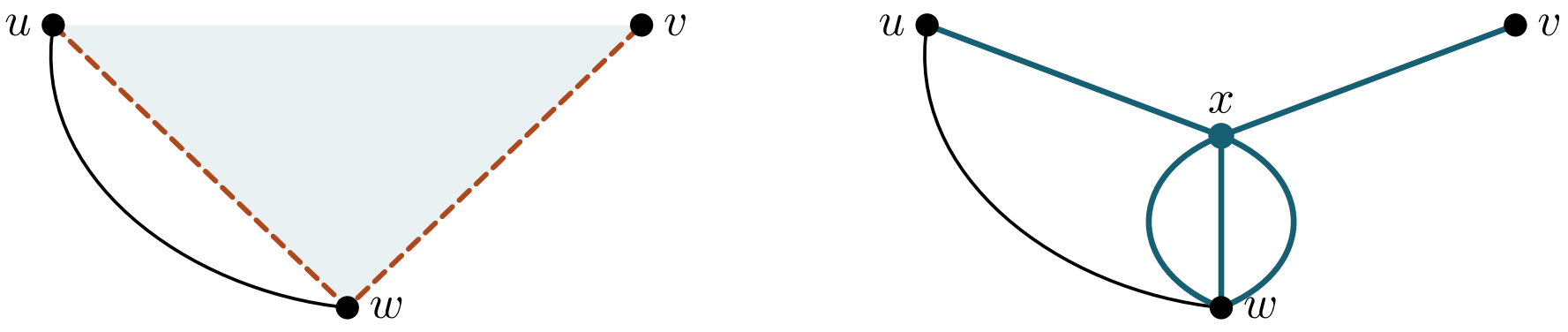
\begin{figure}[!htbp]
\centering
\tikzset{
  edgeplus/.style={accent,line width=1.25pt},
  edgeout/.style={warm,densely dashed,line width=1.1pt},
  anchorpoint/.style={circle,fill=black,inner sep=1.75pt},
  gain/.style={circle,fill=accent,inner sep=1.95pt},
  lab/.style={font=\small}}
\begin{tikzpicture}[line width=.7pt,line join=round,line cap=round,
  every label/.style={font=\small,inner sep=1.5pt},x=.84cm,y=.83cm]
\foreach \st/\off in {0/0,1/6.55}{
 \begin{scope}[xshift=\off cm]
 \coordinate (u) at (.55,2.55); \coordinate (v) at (5.8,2.55);
 \coordinate (w) at (3.175,0); \coordinate (x) at (3.175,1.55);
 \draw (u) .. controls (.34,1.20) and (1.72,.15) .. (w);
 \ifnum\st=0
   \fill[accent!9] (w)--(u)--(v)--cycle;
   \draw[edgeout] (u)--(w)--(v);
   \node[lab] at (3.175,-.68) {(a) Before the split};
 \else
   \draw[edgeplus] (u)--(x)--(v) (x)--(w)
      (x) .. controls +(-158:.93) and +(158:.93) .. (w)
      (x) .. controls +(-22:.93) and +(22:.93) .. (w);
   \node[gain,label=above:$x$] at (x) {};
   \node[lab] at (3.175,-.68) {(b) Three copies of $wx$};
 \fi
 \foreach \p/\ang in {u/180,v/0,w/0} \node[anchorpoint,label={\ang:$\p$}] at (\p) {};
 \end{scope}}
\end{tikzpicture}
\caption{The split at $w$ for $g=5$ in Proposition~\ref{sp:prop:small}.
Replace the two dashed edges in (a) inside the shaded sector. A second
copy of $wu$ survives, so only the adjacency $wv$ can be lost.}
\label{fig:split}
\end{figure}

%% file: main.bbl
\begin{thebibliography}{99}
\small\raggedright
\setlength{\itemsep}{5pt}\setlength{\parskip}{0pt}

\bibitem{sp:mfcs} A. Bar-Noy, T. B\"ohnlein, D. Peleg, Y. Ran and D. Rawitz, \href{https://doi.org/10.4230/LIPIcs.MFCS.2024.18}{Sparse graphic degree sequences have planar realizations}, in \emph{MFCS 2024}, LIPIcs \textbf{306} (2024), 18:1--18:17.

\bibitem{bn} A. Bar-Noy, T. Böhnlein, D. Peleg, Y. Ran and D. Rawitz, \href{https://doi.org/10.1002/jgt.70081}{Sparse graphic degree sequences have planar realizations}, \emph{J. Graph Theory} \textbf{113} (2026), 571--594.

\bibitem{bm} J. A. Bondy and U. S. R. Murty, \emph{Graph Theory with Applications}, Macmillan, 1976, Appendix IV, Problem 35.

\bibitem{bowen} R. Bowen, \href{https://doi.org/10.4153/CMB-1966-016-x}{On sums of valencies in planar graphs}, \emph{Canad. Math. Bull.} \textbf{9} (1966), 111--114.

\bibitem{ckk} V. Chv\'atal, D. A. Klarner and D. E. Knuth, \href{https://users.encs.concordia.ca/~chvatal/Stan-CS-TR-72-292.pdf}{Selected combinatorial research problems}, Tech. Rep. STAN-CS-72-292, Stanford University, 1972.

\bibitem{devos} M. DeVos, A. Georgakopoulos, B. Mohar and R. \v S\'amal, \href{https://doi.org/10.1007/s00454-010-9264-1}{An Eberhard-like theorem for pentagons and heptagons}, \emph{Discrete Comput. Geom.} \textbf{44} (2010), 931--945.

\bibitem{eberhard} V. Eberhard, \href{https://books.google.com/books?id=8j5akHSda5wC}{\emph{Zur Morphologie der Polyeder}}, B. G. Teubner, Leipzig, 1891.

\bibitem{sp:eg} P. Erd\H{o}s and T. Gallai, Gr\'afok el\H{o}\'irt foksz\'am\'u
pontokkal, \emph{Mat. Lapok} \textbf{11} (1960), 264--274.

\bibitem{sp:kiraly} Z. Kir\'aly, \href{https://egres.elte.hu/www/tr-11-11.html}{Recognizing graphic degree sequences and generating all realizations}, Tech. Rep. TR-2011-11, Egerv\'ary Research Group, Budapest, 2011.

\bibitem{miller} J. W. Miller, \href{https://doi.org/10.1016/j.disc.2012.11.027}{Reduced criteria for degree sequences}, \emph{Discrete Math.} \textbf{313} (2013), 550--562.

\bibitem{mishra} N. Mishra, D. G. Sarvate, A. Chisholm and J. J. Raab, \href{https://combinatorialpress.com/article/jcmcc/Volume\%20066/vol-066-paper\%202.pdf}{A note on non-regular planar graphs}, \emph{J. Combin. Math. Combin. Comput.} \textbf{66} (2008), 17--31.

\bibitem{owens} A. B. Owens, \href{https://doi.org/10.1016/0095-8956(71)90030-X}{On the planarity of regular incidence sequences}, \emph{J. Combin. Theory Ser. B} \textbf{11} (1971), 201--212.

\bibitem{sh} E. F. Schmeichel and S. L. Hakimi, \href{https://doi.org/10.1137/0132048}{On planar graphical degree sequences}, \emph{SIAM J. Appl. Math.} \textbf{32} (1977), 598--609.

\bibitem{tv} A. Tripathi and S. Vijay, \href{https://doi.org/10.1016/S0012-365X(02)00886-5}{A note on a theorem of Erd\H{o}s \& Gallai}, \emph{Discrete Math.} \textbf{265} (2003), 417--420.

\bibitem{combined} Z. Zhang and R. Tian, \emph{Potentially planar degree sequences: characterization and complexity}, \href{https://arxiv.org/abs/2611.32060v2}{arXiv:2611.32060v2}, 2026.

\bibitem{companion} Z. Zhang and R. Tian, Lean~4 proofs and computational checks for
\href{https://github.com/Myyura/math/tree/main/potentially-planar-degree-sequences/sparse-boundaries-and-beyond}{\emph{Planar realizations of degree sequences at the sparse boundary and beyond}}, 2026.
\href{https://github.com/Myyura/math/tree/1bf5392104d20a11bbe4e4b7fa79a151c7c6ff75/potentially-planar-degree-sequences/sparse-boundaries-and-beyond}{\texttt{Myyura/math}, revision \texttt{1bf5392104d2}}.
\end{thebibliography}
